\documentclass[12pt,fleqn]{article}

\usepackage{amsmath,amssymb,amsthm}
\usepackage{geometry} 
\usepackage[numbers]{natbib}
\usepackage[pdfpagemode=UseNone,pdfstartview=FitH,hypertexnames=false]{hyperref}

\newcommand{\A}{{\mathcal A}}
\newcommand{\As}[1][]{A_\sigma #1}
\newcommand{\abs}[1]{\left|#1\right|}

\newcommand{\Bs}[1][]{B_\sigma #1}
\newcommand{\bdry}[1]{\partial #1}

\newcommand{\bgset}[1]{\big\{#1\big\}}
\newcommand{\closure}[1]{\overline{#1}}
\newcommand{\D}{{\mathcal D}}
\newcommand{\dist}[2]{\text{dist}\, (#1,#2)}
\newcommand{\dnorm}[2][]{\left\|#2\right\|_{#1}^\ast}

\newcommand{\eps}{\varepsilon}
\newcommand{\F}{{\mathcal F}}

\newcommand{\halfthin}{\kern 0.08333em}
\newcommand{\loc}{\text{loc}}
\newcommand{\hquad}{\hspace{0.08in}}
\newcommand{\id}{id}
\newcommand{\incl}{\hookrightarrow}
\newcommand{\M}{{\mathcal M}}
\newcommand{\N}{\mathbb N}
\newcommand{\norm}[2][]{\left\|#2\right\|_{#1}}
\renewcommand{\O}{\text{O}}
\newcommand{\PS}[1]{$(\text{PS})_{#1}$}
\newcommand{\QED}{\mbox{\qedhere}}
\newcommand{\R}{\mathbb R}
\newcommand{\RP}{\R \text{P}}
\newcommand{\rad}{\text{rad}}
\newcommand{\restr}[2]{\left.#1\right|_{#2}}
\newcommand{\seq}[1]{\left(#1\right)}
\newcommand{\set}[1]{\left\{#1\right\}}
\newcommand{\wto}{\rightharpoonup}
\newcommand{\Z}{\mathbb Z}

\newcommand{\ds}[1]{\displaystyle #1}

\renewcommand{\o}{\text{o}}

\DeclareMathOperator{\sign}{sign}
\DeclareMathOperator{\supp}{supp}

\newenvironment{enumroman}{\begin{enumerate}

}{\end{enumerate}}

\newtheorem{corollary}{Corollary}[section]
\newtheorem{lemma}[corollary]{Lemma}
\newtheorem{proposition}[corollary]{Proposition}
\newtheorem{theorem}[corollary]{Theorem}

\theoremstyle{definition}
\newtheorem{definition}[corollary]{Definition}

\theoremstyle{remark}
\newtheorem{example}[corollary]{Example}
\newtheorem{remark}[corollary]{Remark}

\numberwithin{equation}{section}

\title{\bf Resonant Br\'{e}zis-Nirenberg problem for scaled operators}
\author{\bf Hichem Hajaiej\\
Department of Mathematics\\
California State University\\
Los Angeles, CA 90032, USA\\
\em hhajaie@calstatela.edu\\
[\bigskipamount]
\bf Kanishka Perera\\
Department of Mathematics\\
Florida Institute of Technology\\
Melbourne, FL 32901, USA\\
\em kperera@fit.edu}
\date{}

\begin{document}

\maketitle

\begin{abstract}
We study the Br\'{e}zis-Nirenberg problem at resonance for a class of nonhomogeneous operators with a scaling structure, where the linear eigenvalue problem is replaced by a nonlinear scaled eigenvalue problem whose eigenvalues are defined using the $\Z_2$-cohomological index. Since there are no eigenspaces in this setting, the linking argument used in the classical resonant problem is not available. We construct a compact descent map on sublevel sets of the associated Rayleigh-type quotient, using convexity, whose iterates preserve the cohomological index and improve regularity. This yields regular compact symmetric sets of prescribed index that take the place of spans of eigenfunctions. We use them to prove an abstract existence theorem for problems with a critical term when the parameter $\lambda$ lies in $[\lambda_k,\lambda_{k+1})$, including the resonant case $\lambda = \lambda_k$. As an application, we obtain nontrivial radial solutions of the critical Schr\"{o}dinger-Poisson-Slater equation in $\R^N$ at every scaled eigenvalue when $N \ge 5$, and for $3/2 < p < 2$ when $N = 4$. The same argument also recovers the existence of solutions between consecutive eigenvalues for all $N \ge 4$ and $1 < p < N/(N - 2)$.
\end{abstract}

\begin{center}
\begin{minipage}{12cm}
\footnotesize \tableofcontents
\end{minipage}
\end{center}

\newpage

\section{Introduction}

In their celebrated paper \cite{MR709644}, Br\'{e}zis and Nirenberg considered the problem
\begin{equation} \label{BN}
\left\{\begin{aligned}
- \Delta u & = \lambda u + |u|^{2^\ast - 2}\, u && \text{in } \Omega\\[5pt]
u & = 0 && \text{on } \bdry{\Omega},
\end{aligned}\right.
\end{equation}
where $\Omega$ is a bounded domain in $\R^N,\, N \ge 3$, $\lambda > 0$ is a parameter, and $2^\ast = 2N/(N - 2)$ is the critical Sobolev exponent. They showed that this problem has a positive solution for all $\lambda \in (0,\lambda_1)$ when $N \ge 4$, where $\lambda_1 > 0$ is the first Dirichlet eigenvalue of $- \Delta$ in $\Omega$. For $\lambda \ge \lambda_1$, Capozzi et al.\! \cite{MR831041} showed that problem \eqref{BN} has a nontrivial solution when $N \ge 5$, or $N = 4$ and $\lambda$ is not an eigenvalue (see also Gazzola and Ruf \cite{MR1441856}). So the resonant case, where $\lambda$ is an eigenvalue, requires a stronger restriction on the dimension. The reason is that the solution is obtained by a linking argument in which a concentrating family of truncated Aubin-Talenti functions is added to the span of the eigenfunctions associated with the eigenvalues that are less than or equal to $\lambda$, and when $\lambda$ is an eigenvalue, the quadratic part of the variational functional vanishes on some of these eigenfunctions and can no longer absorb the interaction between the two.

A general framework for studying problems of this type for operators that are not homogeneous, but have a scaling structure, was recently introduced in Mercuri and Perera \cite{MR5043800}. The prototype is the Schr\"{o}dinger-Poisson-Slater equation
\begin{equation} \label{intro-sps}
- \Delta u + \left(\frac{1}{|x|^{N-2}} \star |u|^p\right) |u|^{p-2}\, u = \lambda\, |u|^{p-1}\, u + |u|^{2^\ast - 2}\, u \quad \text{in } \R^N,
\end{equation}
where the left-hand side is the sum of a term that is homogeneous of degree $1$ and a nonlocal term that is homogeneous of degree $2p - 1$. This operator is not homogeneous, but it and the first term on the right-hand side transform in the same way under the scaling $u_t(x) = t^{2/(p-1)}\, u(tx)$, so the nonlinear eigenvalue problem
\[
- \Delta u + \left(\frac{1}{|x|^{N-2}} \star |u|^p\right) |u|^{p-2}\, u = \lambda\, |u|^{p-1}\, u \quad \text{in } \R^N
\]
plays the role of the linear eigenvalue problem for problem \eqref{BN}. In the abstract setting, one considers a reflexive Banach space $W$ with a scaling $(u,t) \mapsto u_t$ and equations of the form
\begin{equation} \label{intro-abstract}
\As(u) = \lambda \Bs(u) + K'(u) \quad \text{in } W^\ast,
\end{equation}
where $\As$ and $\Bs$ are scaled operators, i.e., odd potential operators satisfying
\[
\As(u_t) v_t = t^\sigma \As(u) v, \qquad \Bs(u_t) v_t = t^\sigma \Bs(u) v \quad \forall u, v \in W,\, t \ge 0
\]
for some $\sigma > 0$, and $K$ is a functional that scales with a higher power of $t$. It was shown in \cite{MR5043800} that the scaled eigenvalue problem $\As(u) = \lambda \Bs(u)$ has a sequence of eigenvalues $\lambda_k \nearrow \infty$, defined by a minimax scheme involving the $\Z_2$-cohomological index of Fadell and Rabinowitz \cite{MR0478189} on the manifold $\M = \bgset{u \in W : I_\sigma(u) = 1}$, where $I_\sigma$ is the potential of $\As$.

Results of Br\'{e}zis-Nirenberg type for equations of the form \eqref{intro-abstract} were obtained in \cite{MR5043800,MarMePe,Pe25} when $\lambda$ is not one of these eigenvalues. In particular, it was shown in \cite{Pe25}, using a linking theorem based on scaling and the cohomological index proved there, that equation \eqref{intro-sps} has a nontrivial radial solution for all $\lambda > 0$ that are not in the sequence $\seq{\lambda_k}$ when $N \ge 4$ and $1 < p < N/(N - 2)$. The resonant case $\lambda = \lambda_k$ was left open there, and it is posed as a problem for a more general equation in \cite[Remark 4.20]{Pe25}. A related equation, with the Riesz potential of order $\alpha$ in place of the Newtonian kernel, was studied by Perera and Silva \cite{PeSi}. For $\alpha = 2$ it reduces to equation \eqref{intro-sps} up to a normalizing constant. Using Pohozaev's identity and the Nehari manifold, they consider solutions with prescribed energy and, for a scaled perturbation and $\alpha > 1$, obtain under their assumptions a nontrivial solution for $\lambda$ in an interval $(\widetilde{\lambda}_k,\lambda_k)$ to the left of $\lambda_k$, where $\widetilde{\lambda}_k \ge 0$ is defined by their method. That result does not include the values $\lambda = \lambda_k$.

The purpose of the present paper is to introduce an argument for dealing with the resonant case in this setting and to apply it to equation \eqref{intro-sps}. The difficulty is twofold. First, since $\As$ and $\Bs$ are nonlinear, there are no eigenspaces. Their role in the linking argument is played by a compact symmetric subset $A_0$ of the sublevel set $\widetilde{\Psi}^{\lambda_k} = \bgset{u \in \M : I_\sigma(u) \le \lambda_k\halfthin J_\sigma(u)}$ of cohomological index $k$, where $J_\sigma$ is the potential of $\Bs$, when $\lambda_k < \lambda_{k+1}$. In the linking argument, concentrating functions are added to the elements of $A_0$. When $\lambda_k < \lambda < \lambda_{k+1}$, the functional $F = I_\sigma - \lambda\halfthin J_\sigma$ is negative and bounded away from zero on $A_0$, so it suffices to know that the interaction between the two is small. When $\lambda = \lambda_k$, $F$ is only nonpositive on $A_0$, and the interaction has to be compared with the energy gained from the concentrating functions. This requires a rate. Second, a rate requires regularity, and an arbitrary compact subset of $\widetilde{\Psi}^{\lambda_k}$ has none beyond that of the elements of $W$. In the classical case this issue does not arise since eigenfunctions are smooth.

We resolve both difficulties by constructing the set $A_0$ in a way that builds in regularity. Assuming that $I_\sigma$ is strictly convex and satisfies $I_\sigma(u)/\norm{u} \to \infty$ as $\norm{u} \to \infty$ and that $J_\sigma$ is convex, we show that the equation $\As(v) = f$ has a unique solution $v = R(f)$ for each $f \in W^\ast$ and that
\[
T(u) = \pi(R(\Bs(u)/J_\sigma(u))), \quad u \in \M,
\]
where $\pi$ is the projection onto $\M$ along scaling orbits, defines an odd continuous map of $\M$ into itself that is compact on the sublevel sets of the Rayleigh-type quotient $\widetilde{\Psi}(u) = 1/J_\sigma(u)$ and does not increase it (see Lemma \ref{lem:descent}). It follows that for every $l \ge 1$, the closure $K_{\lambda_k,\halfthin l}$ of $T^l(\widetilde{\Psi}^{\lambda_k})$ is a compact symmetric subset of $\widetilde{\Psi}^{\lambda_k}$ of the same index (see Theorem \ref{thm:descent}).

Moreover, each element of $T^l(\widetilde{\Psi}^{\lambda_k})$ solves an equation of the form $\As(u) = \mu\halfthin \Bs(\widetilde{u}_s)$ with $\widetilde{u} \in T^{l-1}(\widetilde{\Psi}^{\lambda_k})$ and $\mu$ and $s$ in fixed compact subintervals of $(0,\infty)$ (see Lemma \ref{lem:representation}). So each application of $T$ amounts to one step of a regularity bootstrap, performed uniformly on the whole set, and $K_{\lambda_k,\halfthin l}$ is as regular as the equation allows when $l$ is sufficiently large. This construction replaces the span of the first $k$ eigenfunctions in the classical argument. For homogeneous operators such as the $p$-Laplacian, it reduces to the iterative scheme of Degiovanni and Lancelotti \cite{MR2514055} (see Remark \ref{rem:DL}), but it does not require homogeneity, and we believe that it will be useful in other problems where a regular compact set of prescribed index is needed.

Our main abstract result is Theorem \ref{thm:resonant}, which gives a nontrivial solution of the equation
\[
\As(u) = \lambda\halfthin \Bs(u) + K'(u) \quad \text{in } W^\ast
\]
with $\lambda_k \le \lambda < \lambda_{k+1}$ below a compactness threshold under explicit conditions on the set $A_0$ and on a homotopy that contracts it to a point of $\M$. For $A_0 = K_{\lambda_k,\halfthin l}$ and the homotopy obtained by scaling $A_0$ down while scaling a fixed element $v$ up, these conditions reduce to showing that $\pi(v) \notin A_0$ and to an estimate for the functional on the sums $u_s + v$ for $u \in A_0$ and $s$ in a bounded interval that is fixed in advance (see Corollary \ref{cor:criterion}). When the scaling is $u_t = tu$, Theorem \ref{thm:resonant} is closely related to the abstract result in \cite{MR4693818} for homogeneous operators (see Remark \ref{rem:homogeneous}).

As an application, we prove that equation \eqref{intro-sps} has a nontrivial radial solution for every $k \ge 1$ when $\lambda = \lambda_k$ and either $N \ge 5$ and $1 < p < N/(N - 2)$, or $N = 4$ and $3/2 < p < 2$, and also when $\lambda_k < \lambda < \lambda_{k+1}$, for all $N \ge 4$ and $1 < p < N/(N - 2)$ (see Theorem \ref{thm:sps}). The second case was obtained in \cite{Pe25} by a different argument, and here both cases follow from the same construction. Together with the result of \cite{Pe25} for $\lambda \in (0,\lambda_1)$, this gives a nontrivial radial solution for all $\lambda > 0$ in the ranges of the first case (see Corollary \ref{cor:sps}).

In the proof, the elements of $T^{l_0}(\widetilde{\Psi}^{\lambda_k})$ are shown to be locally bounded, uniformly, for a suitable $l_0$ depending only on $N$ and $p$. One further iteration gives a uniform local bound on their Laplacians. This allows us to add truncated Aubin-Talenti functions directly to the elements of $K_{\lambda_k,\halfthin l_0+1}$, without truncating the latter, and to estimate the interaction terms against the energy gain of the concentrating functions. The restriction on $p$ when $N = 4$ comes from this balance and is the counterpart of the restriction $N \ge 5$ in the classical resonant problem (see Remark \ref{rem:sps-classical}).

The paper is organized as follows. In Section \ref{sec:prelim} we recall the notions of scaling and scaled operator, the cohomological index, and the scaled eigenvalue problem, construct the compact descent map $T$, and recall the scaled linking theorem of \cite{Pe25}. In Section \ref{sec:resonant} we prove our abstract results for problems with $\lambda_k \le \lambda < \lambda_{k+1}$. Section \ref{sec:sps} contains the application to the Schr\"{o}dinger-Poisson-Slater equation. What we use from \cite{Pe25} is the scaled linking theorem \cite[Theorem 3.16]{Pe25}, basic properties of the function space, the scaling, and the operators, the compactness condition \cite[Proposition 4.9]{Pe25}, and, only in Corollary \ref{cor:sps}, the existence result for $\lambda \in (0,\lambda_1)$.

\section{Scaling-based variational methods} \label{sec:prelim}

\subsection{Scalings}

Let $W$ be a reflexive Banach space. The following notion of a scaling in $W$ was introduced in \cite{MR5043800}.

\begin{definition}[{\cite[Definition 1.1]{MR5043800}}]
A scaling in $W$ is a continuous mapping
\[
W \times [0,\infty) \to W, \quad (u,t) \mapsto u_t
\]
satisfying
\begin{enumerate}
\item[$(A_1)$] $(u_{t_1})_{t_2} = u_{t_1 t_2}$ for all $u \in W$ and $t_1, t_2 \ge 0$;
\item[$(A_2)$] $(\tau u)_t = \tau u_t$ for all $u \in W$, $\tau \in \R$, and $t \ge 0$;
\item[$(A_3)$] $u_0 = 0$ and $u_1 = u$ for all $u \in W$;
\item[$(A_4)$] $u_t$ is bounded on bounded sets in $W \times [0,\infty)$;
\item[$(A_5)$] there exists $\sigma > 0$ such that $\norm{u_t} = \O(t^\sigma)$ as $t \to \infty$, uniformly in $u$ on bounded sets.
\end{enumerate}
\end{definition}

\subsection{Scaled operators}

Denote by $W^\ast$ the dual of $W$. Recall that $q \in C(W,W^\ast)$ is a potential operator if there is a functional $Q \in C^1(W,\R)$, called a potential for $q$, with Fr\'{e}chet derivative $Q' = q$. By replacing $Q$ with $Q - Q(0)$ if necessary, we may assume that $Q(0) = 0$.

\begin{definition}[{\cite[Definition 2.1]{MR5043800}}]
A scaled operator is an odd potential operator $\As \in C(W,W^\ast)$ that maps bounded sets into bounded sets and satisfies
\[
\As(u_t) v_t = t^\sigma \As(u) v \quad \forall u, v \in W,\, t \ge 0.
\]
\end{definition}

\subsection{Cohomological index}

In this subsection we recall the definition and basic properties of the $\Z_2$-cohomological index of Fadell and Rabinowitz (see \cite{MR0478189}). We will use this index to construct minimax eigenvalues of scaled eigenvalue problems in the next section. Krasnoselskii's genus is not suitable for our purposes here since it lacks the piercing property of the cohomological index.

\begin{definition}[\cite{MR0478189}]
Let $\A$ denote the class of symmetric subsets of $W \setminus \set{0}$. For $A \in \A$, let $\overline{A} = A/\Z_2$ be the quotient space of $A$ with each $u$ and $-u$ identified, let $f : \overline{A} \to \RP^\infty$ be the classifying map of $\overline{A}$, and let $f^\ast : H^\ast(\RP^\infty) \to H^\ast(\overline{A})$ be the induced homomorphism of the Alexander-Spanier cohomology rings. The cohomological index of $A$ is defined by
\[
i(A) = \begin{cases}
0 & \text{if } A = \emptyset\\[5pt]
\sup \set{m \ge 1 : f^\ast(\omega^{m-1}) \ne 0} & \text{if } A \ne \emptyset,
\end{cases}
\]
where $\omega \in H^1(\RP^\infty)$ is the generator of the polynomial ring $H^\ast(\RP^\infty) = \Z_2[\omega]$.
\end{definition}

\begin{example}
The classifying map of the unit sphere $S^N$ in $\R^{N+1},\, N \ge 0$ is the inclusion $\RP^N \incl \RP^\infty$, which induces isomorphisms on the cohomology groups $H^l$ for $l \le N$, so $i(S^N) = N + 1$.
\end{example}

The following proposition summarizes the basic properties of the cohomological index.

\begin{proposition}[\cite{MR0478189}] \label{prop:index-properties}
The index $i : \A \to \N \cup \set{0,\infty}$ has the following properties:
\begin{enumerate}
\item[$(i_1)$] Definiteness: $i(A) = 0$ if and only if $A = \emptyset$.
\item[$(i_2)$] Monotonicity: If there is an odd continuous map from $A$ to $B$ (in particular, if $A \subset B$), then $i(A) \le i(B)$. Thus, equality holds when the map is an odd homeomorphism.
\item[$(i_3)$] Dimension: $i(A) \le \dim W$.
\item[$(i_4)$] Continuity: If $A$ is closed, then there is a closed neighborhood $U \in \A$ of $A$ such that $i(U) = i(A)$. When $A$ is compact, $U$ may be chosen to be a $\delta$-neighborhood $U_\delta(A) = \set{u \in W : \dist{u}{A} \le \delta}$.
\item[$(i_5)$] Subadditivity: If $A$ and $B$ are closed, then $i(A \cup B) \le i(A) + i(B)$.
\item[$(i_6)$] Stability: If $\Sigma A$ is the suspension of $A \ne \emptyset$, obtained as the quotient space of $A \times [-1,1]$ with $A \times \set{1}$ and $A \times \set{-1}$ collapsed to different points, then $i(\Sigma A) = i(A) + 1$.
\item[$(i_7)$] Piercing property: If $C$, $C_0$, and $C_1$ are closed and $\varphi : C \times [0,1] \to C_0 \cup C_1$ is a continuous map such that $\varphi(-u,t) = - \varphi(u,t)$ for all $(u,t) \in C \times [0,1]$, $\varphi(C \times [0,1])$ is closed, $\varphi(C \times \set{0}) \subset C_0$, and $\varphi(C \times \set{1}) \subset C_1$, then $i(\varphi(C \times [0,1]) \cap C_0 \cap C_1) \ge i(C)$.
\item[$(i_8)$] Neighborhood of zero: If $U$ is a bounded closed symmetric neighborhood of $0$, then $i(\bdry{U}) = \dim W$.
\end{enumerate}
\end{proposition}

\subsection{Scaled eigenvalue problems}

Let $\As$ and $\Bs$ be scaled operators satisfying
\begin{enumerate}
\item[$(A_6)$] $\As(u) u > 0$ for all $u \in W \setminus \set{0}$;
\item[$(A_7)$] every sequence $\seq{u_j}$ in $W$ such that $u_j \wto u$ and $\As(u_j)(u_j - u) \to 0$ has a subsequence that converges strongly to $u$;
\item[$(A_8)$] $\Bs(u) u > 0$ for all $u \in W \setminus \set{0}$;
\item[$(A_9)$] if $u_j \wto u$ in $W$, then $\Bs(u_j) \to \Bs(u)$ in $W^\ast$.
\end{enumerate}
The scaled eigenvalue problem
\begin{equation} \label{eigenvalue problem}
\As(u) = \lambda \Bs(u) \quad \text{in } W^\ast
\end{equation}
was studied in \cite{MR5043800}. We say that $\lambda \in \R$ is an eigenvalue of this problem if there is a $u \in W \setminus \set{0}$, called an eigenfunction associated with $\lambda$, satisfying \eqref{eigenvalue problem}. Then $u_t$ is also an eigenfunction associated with $\lambda$ for any $t > 0$ since
\[
\As(u_t) v = \As(u_t) (v_{t^{-1}})_t = t^\sigma \As(u) v_{t^{-1}} = \lambda t^\sigma \Bs(u) v_{t^{-1}} = \lambda \Bs(u_t) (v_{t^{-1}})_t = \lambda \Bs(u_t) v
\]
for all $v \in W$.

The potentials
\begin{equation} \label{potentials}
I_\sigma(u) = \int_0^1 \As(\tau u) u\, d\tau, \quad J_\sigma(u) = \int_0^1 \Bs(\tau u) u\, d\tau, \quad u \in W
\end{equation}
of $\As$ and $\Bs$, respectively, are even, bounded on bounded sets, and have the scaling \linebreak property
\begin{equation} \label{eq:I&J-scaling}
I_\sigma(u_t) = t^\sigma I_\sigma(u), \quad J_\sigma(u_t) = t^\sigma J_\sigma(u) \quad \forall u \in W,\, t \ge 0
\end{equation}
(see \cite[Proposition 2.2]{MR5043800}). By \eqref{potentials}, $(A_6)$, and $(A_8)$,
\begin{equation} \label{eq:I&J-positive}
I_\sigma(u) > 0, \quad J_\sigma(u) > 0 \quad \forall u \in W \setminus \set{0}.
\end{equation}
We assume that $I_\sigma$ and $J_\sigma$ satisfy
\begin{enumerate}
\item[$(A_{10})$] $I_\sigma$ is coercive, i.e., $I_\sigma(u) \to \infty$ as $\norm{u} \to \infty$;
\item[$(A_{11})$] every solution of problem \eqref{eigenvalue problem} satisfies the scaling identity $I_\sigma(u) = \lambda J_\sigma(u)$.
\end{enumerate}
It is also assumed in \cite{MR5043800} that the equation $I_\sigma(tu) = 1$ has a unique positive solution $t$ for each $u \in W \setminus \set{0}$. This follows from $(A_6)$ and $(A_{10})$ since $I_\sigma(0) = 0$,
\[
\frac{d}{dt}\, I_\sigma(tu) = \As(tu) u > 0 \quad \forall t > 0,
\]
and $I_\sigma(tu) \to \infty$ as $t \to \infty$.

We have $I_\sigma'(0) = \As(0) = 0$ since $\As$ is odd, so the origin is a critical point of $I_\sigma$. It is the only critical point of $I_\sigma$ since
\[
I_\sigma'(u) u = \As(u) u > 0 \quad \forall u \in W \setminus \set{0}
\]
by $(A_6)$. So $I_\sigma(0) = 0$ is the only critical value of $I_\sigma$, and hence it follows from the implicit function theorem that
\[
\M = \bgset{u \in W : I_\sigma(u) = 1}
\]
is a $C^1$-Finsler manifold. Since $I_\sigma$ is continuous, even, and coercive, we see that $\M$ is complete, symmetric, and bounded. Let
\[
\Psi(u) = \frac{1}{J_\sigma(u)}, \quad u \in W \setminus \set{0}
\]
and let $\widetilde{\Psi} = \restr{\Psi}{\M}$. Then eigenvalues of problem \eqref{eigenvalue problem} coincide with critical values of $\widetilde{\Psi}$ (see \cite[Proposition 2.5]{MR5043800}).

Denote by $\F$ the class of symmetric subsets of $\M$ and by $i(M)$ the cohomological index of $M \in \F$. For $k \ge 1$, let $\F_k = \bgset{M \in \F : i(M) \ge k}$ and set
\[
\lambda_k := \inf_{M \in \F_k}\, \sup_{u \in M}\, \widetilde{\Psi}(u).
\]
The following theorem was proved in \cite{MR5043800}.

\begin{theorem}[{\cite[Theorem 2.10]{MR5043800}}] \label{thm:eigenvalues}
Assume $(A_1)$--$(A_{11})$. Then $\lambda_k \nearrow \infty$ is a sequence of eigenvalues of problem \eqref{eigenvalue problem}.
\begin{enumroman}
\item \label{thm:eigenvalues.i} The first eigenvalue is given by
    \[
    \lambda_1 = \min_{u \in \M}\, \widetilde{\Psi}(u) > 0.
    \]
\item \label{thm:eigenvalues.ii} If $\lambda_k = \dotsb = \lambda_{k+m-1} = \lambda$ and $E_\lambda$ is the set of eigenfunctions associated with $\lambda$ that lie on $\M$, then $i(E_\lambda) \ge m$.
\item \label{thm:eigenvalues.iii} If $\lambda_k < \lambda < \lambda_{k+1}$, then
    \[
    i(\widetilde{\Psi}^{\lambda_k}) = i(\M \setminus \widetilde{\Psi}_\lambda) = i(\widetilde{\Psi}^\lambda) = i(\M \setminus \widetilde{\Psi}_{\lambda_{k+1}}) = k,
    \]
    where $\widetilde{\Psi}^\lambda = \bgset{u \in \M : \widetilde{\Psi}(u) \le \lambda}$ and $\widetilde{\Psi}_\lambda = \bgset{u \in \M : \widetilde{\Psi}(u) \ge \lambda}$.
\end{enumroman}
\end{theorem}

\subsection{Compact descent map}

In this subsection we construct a descending compact odd continuous map that preserves the indices of sublevel sets of $\widetilde{\Psi}$. In addition to $(A_1)$--$(A_{11})$, we assume that $I_\sigma$ is strictly convex and satisfies
\begin{equation} \label{(S)}
\frac{I_\sigma(u)}{\norm{u}} \to \infty \hquad \text{as } \norm{u} \to \infty
\end{equation}
and that $J_\sigma$ is convex.

\begin{lemma} \label{lem:As}
For each $f \in W^\ast$, the equation
\begin{equation} \label{As-eqn}
\As(u) = f \quad \text{in } W^\ast
\end{equation}
has a unique solution $u \in W$. The map $R : W^\ast \to W,\, f \mapsto u$ maps bounded sets into bounded sets and is odd and continuous.
\end{lemma}

\begin{proof}
Solutions of equation \eqref{As-eqn} coincide with critical points of the $C^1$-functional
\[
\Phi(u) = I_\sigma(u) - f u, \quad u \in W.
\]
We have
\begin{equation} \label{lower-bound}
\frac{\Phi(u)}{\norm{u}} \ge \frac{I_\sigma(u)}{\norm{u}} - \dnorm{f} \quad \forall u \in W \setminus \set{0},
\end{equation}
where $\dnorm{\cdot}$ is the norm in $W^\ast$, so $\Phi$ is bounded from below by \eqref{eq:I&J-positive} and coercive by \eqref{(S)}. By coercivity, every \PS{} sequence of $\Phi$ is bounded, so $\Phi$ satisfies the \PS{} condition by \cite[Proposition 2.3]{MR5043800}. It follows that $\Phi$ has a minimizer $u$, which is a solution of equation \eqref{As-eqn}. Since $I_\sigma$ is strictly convex and hence $\As = I_\sigma'$ is strictly monotone, this solution is unique.

Since $u$ minimizes $\Phi$, $\Phi(u) \le \Phi(0) = 0$, so \eqref{lower-bound} gives
\[
\frac{I_\sigma(u)}{\norm{u}} \le \dnorm{f}.
\]
This together with \eqref{(S)} implies that $R$ maps bounded sets into bounded sets. Since $\As$ is odd, so is $R$.

To see that $R$ is continuous, let $f_j \to f$ in $W^\ast$. We will show that $R(f_j) \to R(f)$ for a renamed subsequence. Set $u_j = R(f_j)$. Since $\seq{f_j}$ is bounded and $R$ maps bounded sets into bounded sets, $\seq{u_j}$ is bounded and hence converges weakly to some $u \in W$ for a renamed subsequence since $W$ is reflexive. Then
\[
\As(u_j)(u_j - u) = f_j\, (u_j - u) = (f_j - f)(u_j - u) + f\, (u_j - u) \to 0,
\]
so $u_j \to u$ for a further subsequence by $(A_7)$. Then $f_j = \As(u_j) \to \As(u)$ by the continuity of $\As$, so $\As(u) = f$ and hence $u = R(f)$. So $R(f_j) \to R(f)$.
\end{proof}

Recall that
\[
\pi(u) = u_{t_u}, \quad t_u = \frac{1}{I_\sigma(u)^{1/\sigma}}
\]
defines an odd continuous projection $\pi : W \setminus \set{0} \to \M$ along scaling orbits (see \cite[Subsection 2.2]{MR5043800}). For $u \in W \setminus \set{0}$, \eqref{eq:I&J-scaling} gives
\begin{equation} \label{psi-tilde-pi}
\widetilde{\Psi}(\pi(u)) = \frac{1}{J_\sigma(u_{t_u})} = \frac{1}{t_u^\sigma\, J_\sigma(u)} = \frac{I_\sigma(u)}{J_\sigma(u)}.
\end{equation}

For each $u \in W \setminus \set{0}$, the equation
\[
\As(v) = \Psi(u)\halfthin \Bs(u) \quad \text{in } W^\ast
\]
has the unique solution $v(u) = R(\Psi(u)\halfthin \Bs(u)) \in W$ by Lemma \ref{lem:As}. Since $\Psi(u)\halfthin \Bs(u) \ne 0$ by $(A_8)$ and \eqref{eq:I&J-positive}, $v(u) \ne 0$. Let $T : W \setminus \set{0} \to \M$ be the odd continuous map defined by
\[
T(u) = \pi(v(u)), \quad v(u) = R(\Psi(u)\halfthin \Bs(u)).
\]

\begin{lemma} \label{lem:descent}
We have $\widetilde{\Psi}(T(u)) \le \widetilde{\Psi}(u)$ for all $u \in \M$.
\end{lemma}

\begin{proof}
By the convexity of $I_\sigma$ and $J_\sigma$,
\[
I_\sigma(v(u)) - I_\sigma(u) \le I_\sigma'(v(u)) (v(u) - u) = \As(v(u)) (v(u) - u) = \widetilde{\Psi}(u)\halfthin \Bs(u) (v(u) - u)
\]
and
\[
J_\sigma(v(u)) - J_\sigma(u) \ge J_\sigma'(u) (v(u) - u) = \Bs(u) (v(u) - u).
\]
Since $\widetilde{\Psi}(u) > 0$ by \eqref{eq:I&J-positive}, this gives
\[
I_\sigma(v(u)) - I_\sigma(u) \le \widetilde{\Psi}(u)\halfthin (J_\sigma(v(u)) - J_\sigma(u)),
\]
which reduces to
\[
\frac{I_\sigma(v(u))}{J_\sigma(v(u))} \le \widetilde{\Psi}(u)
\]
since $I_\sigma(u) = 1 = \widetilde{\Psi}(u)\halfthin J_\sigma(u)$ and $J_\sigma(v(u)) > 0$ by \eqref{eq:I&J-positive}. This together with \eqref{psi-tilde-pi} gives the assertion.
\end{proof}

The main result of this subsection is the following theorem.

\begin{theorem} \label{thm:descent}
Assume that $(A_1)$--$(A_{11})$ hold, $I_\sigma$ is strictly convex and satisfies \eqref{(S)}, and $J_\sigma$ is convex. Then for any $\lambda \ge \lambda_1$ and $l \ge 1$,
\[
K_{\lambda,\halfthin l} := \closure{T^l(\widetilde{\Psi}^\lambda)},
\]
where $T^l$ is the $l$-fold composition of $T$ with itself, is a compact symmetric subset of $\widetilde{\Psi}^\lambda$ with
\[
i(K_{\lambda,\halfthin l}) = i(\widetilde{\Psi}^\lambda).
\]
\end{theorem}

\begin{proof}
By Lemma \ref{lem:descent}, $K_{\lambda,\halfthin l} \subset \closure{\widetilde{\Psi}^\lambda} = \widetilde{\Psi}^\lambda$ since $\widetilde{\Psi}^\lambda$ is closed. Since $\widetilde{\Psi}^\lambda$ is symmetric and $T$ is an odd map, $K_{\lambda,\halfthin l}$ is symmetric.

To show that $K_{\lambda,\halfthin l}$ is compact, it suffices to show that every sequence $\seq{u_j} \subset \widetilde{\Psi}^\lambda$ has a subsequence for which $(T^l(u_j))$ converges in $W$. Since $\M$ is a bounded set by $(A_{10})$, $\seq{u_j}$ is bounded and hence converges weakly to some $u \in W$ for a renamed subsequence since $W$ is reflexive. Then $\Bs(u_j) \to \Bs(u)$ in $W^\ast$ by $(A_9)$ and $J_\sigma(u_j) \to J_\sigma(u)$ by \cite[Proposition 2.4]{MR5043800}. Since $\widetilde{\Psi}(u_j) \le \lambda$, $J_\sigma(u_j) \ge 1/\lambda$ and hence $J_\sigma(u) \ge 1/\lambda > 0$, so $u \ne 0$ and $\widetilde{\Psi}(u_j) \to \Psi(u)$. So $\widetilde{\Psi}(u_j)\halfthin \Bs(u_j) \to \Psi(u)\halfthin \Bs(u)$ in $W^\ast$. Then $v(u_j) \to v(u)$ by the continuity of $R$ and $v(u) \ne 0$ since $u \ne 0$. So $T(u_j) \to T(u)$ by the continuity of $\pi$ and hence $T^l(u_j) \to T^l(u)$ by the continuity of $T$.

Finally, since $T^l(\widetilde{\Psi}^\lambda) \subset K_{\lambda,\halfthin l} \subset \widetilde{\Psi}^\lambda$ and $T^l : \widetilde{\Psi}^\lambda \to T^l(\widetilde{\Psi}^\lambda)$ is an odd continuous map,
\[
i(T^l(\widetilde{\Psi}^\lambda)) \le i(K_{\lambda,\halfthin l}) \le i(\widetilde{\Psi}^\lambda) \le i(T^l(\widetilde{\Psi}^\lambda))
\]
by Proposition \ref{prop:index-properties} $(i_2)$, so equality holds throughout.
\end{proof}

\begin{remark}
The proof of Theorem \ref{thm:descent} shows that $T$ is a compact map on $\widetilde\Psi^\lambda$, so $l = 1$ suffices for compactness.
\end{remark}

\begin{remark} \label{rem:factors}
The normalizing factors $I_\sigma(v(u))^{-1/\sigma}$ for $u \in \widetilde{\Psi}^\lambda$ lie in a fixed compact subinterval of $(0,\infty)$. Indeed, the proof of Theorem \ref{thm:descent} shows that the closure of $\set{v(u)}$ is compact and excludes $0$, so $I_\sigma$ is bounded from above and away from zero on it.
\end{remark}

The next lemma shows that the elements of $T^l(\widetilde{\Psi}^\lambda)$ solve an equation whose right-hand side is built from an element of $T^{l-1}(\widetilde{\Psi}^\lambda)$, which makes a bootstrap argument possible in the applications. Here $T^0$ is the identity map.

\begin{lemma} \label{lem:representation}
Assume that $(A_1)$--$(A_{11})$ hold, $I_\sigma$ is strictly convex and satisfies \eqref{(S)}, and $J_\sigma$ is convex. Let $\lambda \ge \lambda_1$. Then there exist $0 < s_1 \le s_2$ such that for every $l \ge 1$ and every $u \in T^l(\widetilde{\Psi}^\lambda)$, there exist $\widetilde{u} \in T^{l-1}(\widetilde{\Psi}^\lambda)$, $\mu \in [\lambda_1,\lambda]$, and $s \in [s_1,s_2]$ such that
\begin{equation} \label{representation}
\As(u) = \mu\halfthin \Bs(\widetilde{u}_s) \quad \text{in } W^\ast.
\end{equation}
\end{lemma}

\begin{proof}
By Remark \ref{rem:factors}, there exist $0 < s_1 \le s_2$ such that
\begin{equation} \label{s-bounds}
s_1 \le I_\sigma(v(u))^{- 1/\sigma} \le s_2 \quad \forall u \in \widetilde{\Psi}^\lambda.
\end{equation}
Let $l \ge 1$ and $u \in T^l(\widetilde{\Psi}^\lambda)$. Then $u = T(\widetilde{u}) = v_s$ for some $\widetilde{u} \in T^{l-1}(\widetilde{\Psi}^\lambda)$, where $v = v(\widetilde{u})$ and $s = I_\sigma(v)^{- 1/\sigma}$. Since $T^{l-1}(\widetilde{\Psi}^\lambda) \subset \widetilde{\Psi}^\lambda$ by Lemma \ref{lem:descent}, $s \in [s_1,s_2]$ by \eqref{s-bounds} and $\mu := \widetilde{\Psi}(\widetilde{u}) \in [\lambda_1,\lambda]$ by Theorem \ref{thm:eigenvalues} \ref{thm:eigenvalues.i}. Since $\As$ and $\Bs$ are scaled operators and $\As(v) = \mu\halfthin \Bs(\widetilde{u})$,
\[
\As(u) w = \As(v_s) (w_{1/s})_s = s^\sigma \As(v) w_{1/s} = \mu\halfthin s^\sigma\halfthin \Bs(\widetilde{u}) w_{1/s} = \mu\halfthin \Bs(\widetilde{u}_s) (w_{1/s})_s = \mu\halfthin \Bs(\widetilde{u}_s) w
\]
for all $w \in W$, which is \eqref{representation}.
\end{proof}

\begin{remark} \label{rem:DL}
When $u_t = tu$, scaled operators are $(\sigma - 1)$-homogeneous, so the map $R$ in Lemma \ref{lem:As} is homogeneous of degree $1/(\sigma - 1)$ and $\pi$ is the radial projection onto $\M$. Then $v(u)$ is a positive multiple of $R(\Bs(u))$ and hence
\[
T(u) = \pi(R(\Bs(u))), \quad u \in W \setminus \set{0}.
\]
For the $p$-Laplacian, where $\As(u) = - \Delta_p\, u$ and $\Bs(u) = |u|^{p-2}\, u$ in $W = W^{1,\,p}_0(\Omega)$, this is the normalized resolvent map $u \mapsto \pi((- \Delta_p)^{-1}(|u|^{p-2}\, u))$, and iterating it on a sublevel set of $\widetilde{\Psi}$ is the scheme used by Degiovanni and Lancelotti \cite{MR2514055} to obtain compact symmetric sets of bounded functions with the same index. So Theorem \ref{thm:descent} and Lemma \ref{lem:representation} reduce to their construction in the homogeneous case. The construction given here is more general since it does not require homogeneity. In the nonhomogeneous case the factor $\Psi(u)$ in the definition of $v(u)$ cannot be removed by a normalization, the projection $\pi$ is along scaling orbits rather than rays, and the descent property in Lemma \ref{lem:descent} rests on the convexity of $I_\sigma$ and $J_\sigma$ alone.
\end{remark}

\subsection{Scaled linking theorem}

Let $X$ be a closed subset of $W$, let $A$ be a proper subset of $X$ that is closed and bounded, and let $B$ be a nonempty closed subset of $W$ such that $A \cap B = \emptyset$. Set
\[
\Gamma = \set{\gamma \in C(X,W) : \gamma(X) \text{ is closed and } \restr{\gamma}{A} = \id}.
\]

\begin{definition}
We say that $A$ links $B$ with respect to $X$ if
\[
\gamma(X) \cap B \ne \emptyset \quad \forall \gamma \in \Gamma.
\]
\end{definition}

Let $I \in C(W,\R)$ be an even functional satisfying
\[
I(u_t) = t^\sigma I(u) \quad \forall u \in W,\, t \ge 0
\]
and
\[
I(u) > 0 \quad \forall u \in W \setminus \set{0}.
\]
Let
\[
\M = \bgset{u \in W : I(u) = 1}
\]
and note that $\M$ is closed and symmetric since $I$ is continuous and even. We assume that $\M$ is a bounded set and that each ray starting from the origin intersects $\M$ at exactly one point. The following scaled linking theorem was proved in \cite{Pe25}.

\begin{theorem}[{\cite[Theorem 3.16]{Pe25}}] \label{thm:linking}
Let $E \in C^1(W,\R)$. Let $A_0$ and $B_0$ be disjoint nonempty symmetric subsets of $\M$ such that $A_0$ is compact, $B_0$ is closed, and
\[
i(A_0) = i(\M \setminus B_0) < \infty.
\]
Let $e \in \M$ and let $H \in C(A_0 \times [0,1],\M)$ satisfy
\[
H(u,0) = u, \quad H(u,1) = e \quad \forall u \in A_0.
\]
Let $R > \rho > 0$ and set
\begin{gather*}
X = \set{H(u,\tau)_t : u \in A_0,\, \tau \in [0,1],\, 0 \le t \le R},\\
A = \set{u_t : u \in A_0,\, 0 \le t \le R} \cup \set{H(u,\tau)_R : u \in A_0,\, \tau \in [0,1]},\\
B = \set{u_\rho : u \in B_0}.
\end{gather*}
Assume that
\[
\sup_{u \in A}\, E(u) \le \inf_{u \in B}\, E(u), \qquad \sup_{u \in X}\, E(u) < \infty.
\]
Let $\Gamma = \bgset{\gamma \in C(X,W) : \restr{\gamma}{A} = \id}$ and set
\[
c := \inf_{\gamma \in \Gamma}\, \sup_{u \in \gamma(X)}\, E(u).
\]
Then $\inf_{u \in B}\, E(u) \le c \le \sup_{u \in X}\, E(u)$. If, in addition, $E$ satisfies the {\em \PS{c}} condition, then $c$ is a critical value of $E$.
\end{theorem}

\begin{remark}
Note that the set $X$ in Theorem \ref{thm:linking} is compact since $A_0$ is compact and the scaling is continuous, so $\gamma(X)$ is automatically closed for every $\gamma \in C(X,W)$ and the closedness requirement in the definition of $\Gamma$ may be dropped.
\end{remark}

\section{Critical problems at and above an eigenvalue} \label{sec:resonant}

Throughout this section we assume that $(A_1)$--$(A_{11})$ hold, $I_\sigma$ is strictly convex and satisfies \eqref{(S)}, and $J_\sigma$ is convex. We also assume that the scaling is linear and decays at a definite rate at the origin, i.e.,
\begin{enumerate}
\item[$(A_{12})$] $(u + v)_t = u_t + v_t$ for all $u, v \in W$ and $t \ge 0$;
\item[$(A_{13})$] there exists $\vartheta > 0$ such that $\norm{u_t} = \O(t^\vartheta)$ as $t \to 0$, uniformly in $u$ on bounded sets.
\end{enumerate}
Let $K \in C^1(W,\R)$ be a functional satisfying
\begin{enumerate}
\item[$(K_1)$] $K'$ maps bounded sets into bounded sets;
\item[$(K_2)$] there exists $\gamma > \sigma$ such that $K(u_t) = t^\gamma K(u)$ for all $u \in W$ and $t \ge 0$;
\item[$(K_3)$] $K(u) > 0$ for all $u \in W \setminus \set{0}$.
\end{enumerate}
Note that $K(0) = K(0_0) = 0$ by $(A_3)$ and $(K_2)$, so $K$ is bounded on bounded sets by $(K_1)$.

Let $k \ge 1$ be such that
\begin{equation} \label{gap}
\lambda_k < \lambda_{k+1},
\end{equation}
let $\lambda \in [\lambda_k,\lambda_{k+1})$, and consider the problem
\begin{equation} \label{resonant problem}
\As(u) = \lambda\halfthin \Bs(u) + K'(u) \quad \text{in } W^\ast,
\end{equation}
which is resonant when $\lambda = \lambda_k$.
Solutions of this problem coincide with critical points of the $C^1$-functional
\[
E(u) = F(u) - K(u), \quad u \in W,
\]
where
\[
F(u) = I_\sigma(u) - \lambda\halfthin J_\sigma(u).
\]
By \eqref{eq:I&J-scaling} and $(K_2)$,
\begin{equation} \label{E-scaling}
E(u_t) = t^\sigma F(u) - t^\gamma K(u) \quad \forall u \in W,\, t \ge 0.
\end{equation}
Moreover,
\begin{equation} \label{F-on-M}
F(u) = 1 - \frac{\lambda}{\widetilde{\Psi}(u)} \quad \forall u \in \M.
\end{equation}
In particular, $F \le 1 - \lambda/\lambda_k \le 0$ on the sublevel set $\widetilde{\Psi}^{\lambda_k}$. At resonance this only gives $F \le 0$, with equality on the eigenfunctions associated with $\lambda_k$, so the strict negativity of $F$ that is available on $\widetilde{\Psi}^{\lambda_k}$ when $\lambda > \lambda_k$ is lost.

\subsection{Fiber maximum}

For $w \in W \setminus \set{0}$, set
\[
Q(w) = \frac{F(w)_+}{K(w)^{\sigma/\gamma}},
\]
where $F(w)_+ = \max \set{F(w),0}$, and let
\[
c_{\sigma,\gamma} = \frac{\gamma - \sigma}{\gamma} \left(\frac{\sigma}{\gamma}\right)^{\sigma/(\gamma - \sigma)}.
\]

\begin{lemma} \label{lem:fiber}
For all $w \in W \setminus \set{0}$,
\begin{equation} \label{fiber}
\max_{t \ge 0}\, E(w_t) = c_{\sigma,\gamma}\, Q(w)^{\gamma/(\gamma - \sigma)}
\end{equation}
and
\begin{equation} \label{Q-invariance}
Q(w_s) = Q(w) \quad \forall s > 0.
\end{equation}
In particular, $Q(\pi(w)) = Q(w)$.
\end{lemma}

\begin{proof}
By \eqref{E-scaling}, $E(w_t) = t^\sigma F(w) - t^\gamma K(w)$, where $K(w) > 0$ by $(K_3)$. If $F(w) \le 0$, then the maximum is zero and is attained at $t = 0$. If $F(w) > 0$, then the maximum is attained when $t^{\gamma - \sigma} = \sigma F(w)/\gamma K(w)$ and equals
\[
\frac{\gamma - \sigma}{\gamma} \left(\frac{\sigma F(w)}{\gamma K(w)}\right)^{\sigma/(\gamma - \sigma)} F(w) = c_{\sigma,\gamma}\, \frac{F(w)^{\gamma/(\gamma - \sigma)}}{K(w)^{\sigma/(\gamma - \sigma)}}.
\]
Since $F(w_s) = s^\sigma F(w)$ and $K(w_s)^{\sigma/\gamma} = s^\sigma K(w)^{\sigma/\gamma}$, \eqref{Q-invariance} holds.
\end{proof}

\begin{remark}
In the model case where $W$ is a space of functions on $\R^N,\, N \ge 3$ and
\[
K(u) = \frac{1}{2^\ast} \int_{\R^N} |u|^{2^\ast} dx, \qquad \frac{\gamma}{\sigma} = \frac{2^\ast}{2},
\]
\eqref{fiber} reads
\[
\max_{t \ge 0}\, E(w_t) = \frac{1}{N} \left(\frac{2F(w)_+}{\norm[L^{2^\ast}(\R^N)]{w}^2}\right)^{N/2}.
\]
\end{remark}

\subsection{Linking argument}

Let $c^\ast > 0$ and assume that
\begin{enumerate}
\item[$(K_4)$] $E$ satisfies the \PS{c} condition for all $c \in (0,c^\ast)$.
\end{enumerate}
Let $Q^\ast > 0$ be defined by
\[
c_{\sigma,\gamma}\, (Q^\ast)^{\gamma/(\gamma - \sigma)} = c^\ast
\]
and set
\[
\kappa = \sup_{u \in \M}\, K(u),
\]
which is finite since $\M$ is bounded and $K$ is bounded on bounded sets.

\begin{theorem} \label{thm:resonant}
Assume \eqref{gap}, let $\lambda \in [\lambda_k,\lambda_{k+1})$, and let $\lambda' \in (\lambda,\lambda_{k+1})$. Let $A_0$ be a compact symmetric subset of $\M$ with
\begin{equation} \label{A0-hyp}
i(A_0) = k, \qquad \widetilde{\Psi}(u) < \lambda' \quad \forall u \in A_0.
\end{equation}
Let $e \in \M$ and let $H \in C(A_0 \times [0,1],\M)$ satisfy
\[
H(u,0) = u, \quad H(u,1) = e \quad \forall u \in A_0.
\]
If
\begin{equation} \label{defect}
\sup_{u \in A_0}\, Q(u) \le \frac{1}{\kappa^{\sigma/\gamma}} \left(1 - \frac{\lambda}{\lambda'}\right)
\end{equation}
and
\begin{equation} \label{cone}
\sup_{(u,\tau) \in A_0 \times [0,1]}\, Q(H(u,\tau)) < Q^\ast,
\end{equation}
then problem \eqref{resonant problem} has a nontrivial solution $u$ with $0 < E(u) < c^\ast$.
\end{theorem}

\begin{proof}
We apply Theorem \ref{thm:linking} with $I = I_\sigma$. The functional $I_\sigma$ is continuous, even, positive on $W \setminus \set{0}$ by \eqref{eq:I&J-positive}, and satisfies $I_\sigma(u_t) = t^\sigma I_\sigma(u)$ by \eqref{eq:I&J-scaling}, and $\M$ is bounded by $(A_{10})$. For $u \in W \setminus \set{0}$,
\[
\frac{d}{d\tau}\, I_\sigma(\tau u) = \As(\tau u) u = \frac{1}{\tau}\, \As(\tau u) (\tau u) > 0 \quad \forall \tau > 0
\]
by $(A_6)$, and $I_\sigma(\tau u) \to \infty$ as $\tau \to \infty$ by $(A_{10})$, so each ray starting from the origin intersects $\M$ at exactly one point.

Let $B_0 = \widetilde{\Psi}_{\lambda'}$. Then $B_0$ is a closed symmetric subset of $\M$ that is disjoint from $A_0$ by \eqref{A0-hyp}. It is nonempty since it contains the eigenfunctions associated with $\lambda_{k+1}$ that lie on $\M$. By Theorem \ref{thm:eigenvalues} \ref{thm:eigenvalues.iii},
\[
i(\M \setminus B_0) = i(\M \setminus \widetilde{\Psi}_{\lambda'}) = k = i(A_0).
\]

Set $\theta = 1 - \lambda/\lambda' > 0$. For $u \in B_0$, $F(u) \ge \theta$ by \eqref{F-on-M}, so
\[
E(u_\rho) \ge \theta \rho^\sigma - \kappa \rho^\gamma \quad \forall \rho \ge 0
\]
by \eqref{E-scaling}. As in the proof of Lemma \ref{lem:fiber}, taking $\rho > 0$ with $\rho^{\gamma - \sigma} = \sigma \theta/\gamma \kappa$ gives
\begin{equation} \label{inf-B}
\inf_{u \in B}\, E(u) \ge b_0 := c_{\sigma,\gamma} \left(\frac{\theta}{\kappa^{\sigma/\gamma}}\right)^{\gamma/(\gamma - \sigma)} > 0,
\end{equation}
where $B = \set{u_\rho : u \in B_0}$.

The set $H(A_0 \times [0,1])$ is a compact subset of $\M$, so
\[
\kappa_1 := \inf_{w \in H(A_0 \times [0,1])}\, K(w) > 0
\]
by $(K_3)$. Since $F \le 1$ on $\M$ by \eqref{F-on-M} and \eqref{eq:I&J-positive},
\[
E(w_R) \le R^\sigma - \kappa_1 R^\gamma \le 0 \quad \forall w \in H(A_0 \times [0,1])
\]
if $R > \rho$ is sufficiently large by \eqref{E-scaling}. On the other hand, for $u \in A_0$ and $t \ge 0$,
\[
E(u_t) \le c_{\sigma,\gamma}\, Q(u)^{\gamma/(\gamma - \sigma)} \le b_0
\]
by Lemma \ref{lem:fiber} and \eqref{defect}. So
\[
\sup_{u \in A}\, E(u) \le b_0 \le \inf_{u \in B}\, E(u)
\]
by \eqref{inf-B}, where $A$ is as in Theorem \ref{thm:linking}. Finally, with $X$ as in Theorem \ref{thm:linking},
\[
\sup_{u \in X}\, E(u) \le c_{\sigma,\gamma} \left(\sup_{(u,\tau) \in A_0 \times [0,1]}\, Q(H(u,\tau))\right)^{\gamma/(\gamma - \sigma)} < c^\ast
\]
by Lemma \ref{lem:fiber} and \eqref{cone}. So the minimax level $c$ in Theorem \ref{thm:linking} satisfies $0 < b_0 \le c < c^\ast$ and hence is a critical value of $E$ by $(K_4)$. Since $E(0) = 0$, the corresponding critical point is nontrivial.
\end{proof}

\begin{remark}
If $A_0 \subset \widetilde{\Psi}^{\lambda_k}$, then $F \le 0$ on $A_0$ by \eqref{F-on-M}, so $Q = 0$ on $A_0$ and \eqref{defect} holds trivially. In this case $E \le 0$ on the set $A$ in Theorem \ref{thm:linking} when $R$ is sufficiently large, so $\sup_A E \le 0 < \inf_B E$, and only the case of strict inequality in that theorem is needed. More generally, \eqref{defect} allows sets on which $F$ takes small positive values. Note that the right-hand side of \eqref{defect} depends only on $\lambda$, $\lambda'$, and $K$.
\end{remark}

The set $A_0$ in Theorem \ref{thm:resonant} is provided by the compact descent map. For every $l \ge 1$, the set $K_{\lambda_k,\halfthin l}$ is a compact symmetric subset of $\widetilde{\Psi}^{\lambda_k}$ with $i(K_{\lambda_k,\halfthin l}) = i(\widetilde{\Psi}^{\lambda_k}) = k$ by Theorem \ref{thm:descent} and Theorem \ref{thm:eigenvalues} \ref{thm:eigenvalues.iii}. So $A_0 = K_{\lambda_k,\halfthin l}$ satisfies \eqref{A0-hyp}, and it satisfies \eqref{defect} since $F \le 0$ on $\widetilde{\Psi}^{\lambda_k}$.

\subsection{Scaling homotopy}

A natural choice for the homotopy $H$ in Theorem \ref{thm:resonant} is obtained by scaling $A_0$ down to the origin while scaling a fixed element up from the origin. The next proposition reduces \eqref{cone} for this homotopy to a uniform bound on a cone.

\begin{proposition} \label{prop:homotopy}
Let $A_0$ be a compact symmetric subset of $\M$ and let $v \in W \setminus \set{0}$ be such that $e := \pi(v) \notin A_0$. Then
\[
H(u,\tau) = \pi(u_{1 - \tau} + v_\tau), \quad (u,\tau) \in A_0 \times [0,1]
\]
defines a map $H \in C(A_0 \times [0,1],\M)$ with $H(u,0) = u$ and $H(u,1) = e$ for all $u \in A_0$, and
\begin{equation} \label{cone-reduction}
\sup_{(u,\tau) \in A_0 \times [0,1]}\, Q(H(u,\tau)) = \sup_{u \in A_0,\, s \ge 0}\, Q(u_s + v).
\end{equation}
\end{proposition}

\begin{proof}
First we show that $u_{1 - \tau} + v_\tau \ne 0$ for all $(u,\tau) \in A_0 \times [0,1]$. For $\tau = 0$, this sum equals $u \ne 0$ by $(A_3)$. For $\tau \in (0,1]$, setting $s = (1 - \tau)/\tau \ge 0$,
\begin{equation} \label{sum-scaling}
u_{1 - \tau} + v_\tau = (u_s)_\tau + v_\tau = (u_s + v)_\tau
\end{equation}
by $(A_1)$ and $(A_{12})$. If $(u_s + v)_\tau = 0$, then $u_s + v = ((u_s + v)_\tau)_{1/\tau} = 0$ by $(A_1)$--$(A_3)$, so $v = (-u)_s$ by $(A_2)$. Then $s > 0$ since $v \ne 0$, and hence
\[
\pi(v) = \pi((-u)_s) = \pi(-u) = -u \in A_0
\]
since $\pi$ is constant on scaling orbits and $A_0$ is symmetric, contrary to assumption.

So $H$ is well-defined, and it is continuous since the scaling and $\pi$ are continuous. We have $H(u,0) = \pi(u) = u$ and $H(u,1) = \pi(v) = e$ by $(A_3)$.

By Lemma \ref{lem:fiber} and \eqref{sum-scaling},
\[
Q(H(u,\tau)) = Q(u_{1 - \tau} + v_\tau) = Q(u_s + v), \quad s = \frac{1 - \tau}{\tau}
\]
for $\tau \in (0,1]$, and $s$ ranges over $[0,\infty)$ as $\tau$ ranges over $(0,1]$. For $\tau = 0$, $Q(H(u,0)) = Q(u)$. Since
\[
Q(u_s + v) = Q((u + v_{1/s})_s) = Q(u + v_{1/s}) \to Q(u) \quad \text{as } s \to \infty
\]
by $(A_1)$, $(A_3)$, $(A_{12})$, Lemma \ref{lem:fiber}, and the continuity of the scaling and of $Q$ on $W \setminus \set{0}$, \eqref{cone-reduction} follows.
\end{proof}

The supremum on the right-hand side of \eqref{cone-reduction} is taken over an unbounded range of scaling parameters. The next proposition shows that large values of $s$ are controlled by the size of $F$ on $A_0$ alone, uniformly with respect to $v$ on bounded sets.

\begin{proposition} \label{prop:large-scaling}
Let $U$ and $V$ be bounded subsets of $W$ and let $\kappa_0 > 0$. Then there exist constants $C > 0$ and $T_0 \ge 1$ such that
\[
Q(u_s + v) \le C \left(F(u)_+ + s^{- \vartheta}\right)
\]
for all $u \in U$ with $K(u) \ge \kappa_0$, $v \in V$, and $s \ge T_0$ with $u_s + v \ne 0$.
\end{proposition}

\begin{proof}
For $s \ge 1$, set $h = v_{1/s}$. By $(A_{13})$ and $(A_4)$, there exists a constant $C > 0$ such that
\[
\norm{h} \le Cs^{- \vartheta} \quad \forall v \in V,\, s \ge 1.
\]
In particular, $u + \tau h$ lies in a fixed bounded set for all $u \in U$, $v \in V$, $s \ge 1$, and $\tau \in [0,1]$. Since $F' = \As - \lambda\, \Bs$ and $K'$ map bounded sets into bounded sets, the mean value theorem gives
\[
F(u + h) \le F(u) + C \norm{h} \le F(u)_+ + Cs^{- \vartheta}, \qquad K(u + h) \ge K(u) - C \norm{h} \ge \kappa_0 - Cs^{- \vartheta}
\]
for a possibly larger constant $C$. Taking $T_0 \ge 1$ so large that $C\halfthin T_0^{- \vartheta} \le \kappa_0/2$ gives $K(u + h) \ge \kappa_0/2$ for $s \ge T_0$. Since $u_s + v = (u + h)_s$ by $(A_1)$, $(A_3)$, and $(A_{12})$, Lemma \ref{lem:fiber} then gives
\[
Q(u_s + v) = Q(u + h) = \frac{F(u + h)_+}{K(u + h)^{\sigma/\gamma}} \le \left(\frac{2}{\kappa_0}\right)^{\sigma/\gamma}\! \left(F(u)_+ + Cs^{- \vartheta}\right). \QED
\]
\end{proof}

Combining Theorem \ref{thm:resonant} with Theorem \ref{thm:descent} and Propositions \ref{prop:homotopy} and \ref{prop:large-scaling} gives the following criterion, which is the form used in the application. The point of the formulation is that the range $[0,s_0]$ of scaling parameters in \ref{cor:criterion.ii} is fixed before the integer $l$ and the element $v$ are chosen.

\begin{corollary} \label{cor:criterion}
Assume \eqref{gap}, let $\lambda \in [\lambda_k,\lambda_{k+1})$, and let $V$ be a bounded subset of $W \setminus \set{0}$. Then there exists $s_0 > 0$, depending only on $V$ for the given $\lambda$, such that the following holds. Let $l \ge 1$, let $v \in V$, and set $A_0 = K_{\lambda_k,\halfthin l}$. If
\begin{enumroman}
\item \label{cor:criterion.i} $\pi(v) \notin A_0$,
\item \label{cor:criterion.ii} $\ds{\sup_{u \in A_0,\, 0 \le s \le s_0}\, Q(u_s + v) < Q^\ast}$,
\end{enumroman}
then problem \eqref{resonant problem} has a nontrivial solution $u$ with $0 < E(u) < c^\ast$.
\end{corollary}

\begin{proof}
By Lemma \ref{lem:descent}, $K_{\lambda_k,\halfthin l} \subset K_{\lambda_k,\halfthin 1}$ for all $l \ge 1$. Since $K_{\lambda_k,\halfthin 1}$ is a compact subset of $\M$ by Theorem \ref{thm:descent}, $(K_3)$ gives
\begin{equation} \label{kappa0}
\kappa_0 := \min_{u \in K_{\lambda_k,\halfthin 1}}\, K(u) > 0.
\end{equation}
Applying Proposition \ref{prop:large-scaling} with $U = \M$ and this $\kappa_0$ gives constants $C > 0$ and $T_0 \ge 1$ such that
\begin{equation} \label{large-s}
Q(u_s + v) \le C \left(F(u)_+ + s^{- \vartheta}\right)
\end{equation}
for all $u \in \M$ with $K(u) \ge \kappa_0$, $v \in V$, and $s \ge T_0$ with $u_s + v \ne 0$. Fix $s_0 \ge T_0$ so large that $Cs_0^{- \vartheta} \le Q^\ast/2$.

Let $l$, $v$, and $A_0$ be as in the statement. As noted above, $A_0$ satisfies \eqref{A0-hyp} for any $\lambda' \in (\lambda,\lambda_{k+1})$, $F \le 0$ on $A_0$, and \eqref{defect} holds. By \ref{cor:criterion.i} and Proposition \ref{prop:homotopy}, $H(u,\tau) = \pi(u_{1 - \tau} + v_\tau)$ defines a map $H \in C(A_0 \times [0,1],\M)$ with $H(u,0) = u$ and $H(u,1) = \pi(v)$ for all $u \in A_0$, and $u_s + v \ne 0$ for all $u \in A_0$ and $s \ge 0$. By \eqref{kappa0} and \eqref{large-s},
\[
\sup_{u \in A_0,\, s \ge s_0}\, Q(u_s + v) \le Cs_0^{- \vartheta} \le \frac{Q^\ast}{2}.
\]
Together with \ref{cor:criterion.ii} and \eqref{cone-reduction}, this shows that $H$ satisfies \eqref{cone}. The conclusion now follows from Theorem \ref{thm:resonant} with $e = \pi(v)$.
\end{proof}

\begin{remark}
Corollary \ref{cor:criterion} isolates what has to be verified in a concrete problem. The index and linking requirements are taken care of by Theorem \ref{thm:descent}, and the range of large scaling parameters by Proposition \ref{prop:large-scaling}. What remains, apart from \ref{cor:criterion.i}, is the bounded range \ref{cor:criterion.ii}, where $v$ is taken from a concentrating family and the interaction between $u_s$ and $v$ has to be estimated.
\end{remark}

\begin{remark} \label{rem:homogeneous}
When $u_t = tu$, scaled operators are $(\sigma - 1)$-homogeneous, $\pi$ is the radial projection onto $\M$, and the homotopy in Proposition \ref{prop:homotopy} reduces to the linear homotopy $H(u,\tau) = \pi((1 - \tau)\, u + \tau v)$. In this case Theorem \ref{thm:resonant} is closely related to the general perturbation theorem \cite[Theorem 2.1]{MR4693818}, where the critical term is not assumed to be homogeneous. Without the perturbation terms, the proof of that theorem gives a nontrivial solution at a level in $(0,c^\ast)$ for $\lambda_k \le \lambda < \lambda_{k+1}$ if there exist $R > 0$ and, for all sufficiently small $\delta > 0$, a compact symmetric subset $C_\delta$ of $\widetilde{\Psi}^{\lambda + \delta}$ with $i(C_\delta) = k$ and $w_\delta \in \M \setminus C_\delta$ such that, setting $A_\delta = \set{\pi((1 - \tau)\, v + \tau w_\delta) : v \in C_\delta,\, 0 \le \tau \le 1}$,
\[
\sup_{u \in A_\delta}\, E(Ru) \le 0, \qquad \sup_{u \in A_\delta,\, 0 \le t \le R}\, E(tu) < c^\ast.
\]
When $K$ satisfies $(K_2)$, the first inequality holds automatically for all sufficiently large $R$ and the second is equivalent to \eqref{cone} by Lemma \ref{lem:fiber}. Moreover, the requirement that $\delta$ be small in terms of $R$ in \cite{MR4693818} is replaced with the explicit bound \eqref{defect}, which does not involve $R$. We also note that in the setting of \cite{MR4693818}, $I_\sigma(u) = \norm{u}^\sigma\!/\sigma$ is strictly convex and satisfies \eqref{(S)} since $W$ is uniformly convex and $\sigma > 1$, and $J_\sigma$ is convex since assumption $(B_2)$ there and Young's inequality give
\[
\Bs(u) v \le (\sigma - 1)\, J_\sigma(u) + J_\sigma(v) \quad \forall u, v \in W.
\]
So the sets $C_\delta$ are provided by Theorem \ref{thm:descent}.
\end{remark}

\section{The Schr\"{o}dinger-Poisson-Slater equation} \label{sec:sps}

In this section we apply Corollary \ref{cor:criterion} to the Schr\"{o}dinger-Poisson-Slater equation with a critical term when $\lambda \ge \lambda_1$, with particular attention to the resonant case.

\subsection{Setting and main result}

Let $N \ge 4$ and consider the equation
\begin{equation} \label{sps-eq}
- \Delta u + \left(\frac{1}{|x|^{N-2}} \star |u|^p\right) |u|^{p-2}\, u = \lambda\, |u|^{p-1}\, u + |u|^{2^\ast - 2}\, u \quad \text{in } \R^N,
\end{equation}
where
\begin{equation} \label{sps-p}
1 < p < \frac{N}{N - 2},
\end{equation}
$\lambda > 0$, and $2^\ast = 2N/(N - 2)$. For measurable functions $f, g : \R^N \to [0,\infty)$, set
\[
D(f,g) = \int_{\R^N} \int_{\R^N} \frac{f(x)\, g(y)}{|x - y|^{N-2}}\, dx\, dy,
\]
and recall that
\begin{equation} \label{sps-CS}
D(f,g) \le D(f,f)^{1/2}\, D(g,g)^{1/2}, \qquad D(f,f) \le C \norm[L^{2N/(N+2)}(\R^N)]{f}^2
\end{equation}
for some constant $C > 0$ depending only on $N$, by the positive definiteness of the Coulomb kernel and the Hardy-Littlewood-Sobolev inequality (see, e.g., \cite[Theorems 9.8 and 4.3]{MR1817225}). Let $W$ be the space of radially symmetric functions $u \in \D^{1,\,2}(\R^N)$ such that
\[
D_p(u) := D(|u|^p,|u|^p) < \infty,
\]
equipped with the norm
\[
\norm{u} = \left[\norm[L^2(\R^N)]{\nabla u}^{4p} + D_p(u)^2\right]^{1/4p}.
\]
This is the radial Coulomb-Sobolev space of Mercuri et al.\! \cite{MR3568051}. It coincides with the space $E^{p,2}_{N-1,\halfthin \rad}(\R^N)$ of \cite{Pe25}, with an equivalent norm, since $D_p(u)^{1/2p}$ is a constant multiple of the norm of $u$ in the ball-mass Lebesgue space $L^{p,2}_{N-1}(\R^N)$ for radial $u$ (see \cite[Subsection 4.11]{Pe25}). In particular, $W$ is a reflexive Banach space, $D_p^{1/2p}$ is a norm on $W$, and $W$ is embedded in $L^s(\R^N)$ continuously for $s \in (2_p,2^\ast]$ and compactly for $s \in (2_p,2^\ast)$, where
\begin{equation} \label{2p}
2_p = \frac{2\, [2\, (N - 1)\, p + N - 2]}{3N - 2} < p + 1
\end{equation}
(see \cite[Theorem 2.10]{Pe25} and \cite{MR3568051}).

A weak radial solution of equation \eqref{sps-eq} is a function $u \in W$ such that
\[
\int_{\R^N} \nabla u \cdot \nabla v\, dx + \int_{\R^N} \left(\frac{1}{|x|^{N-2}} \star |u|^p\right) |u|^{p-2}\, uv\, dx = \int_{\R^N} \left(\lambda\, |u|^{p-1}\, u + |u|^{2^\ast - 2}\, u\right) v\, dx \quad \forall v \in W.
\]
Weak radial solutions are solutions in the sense of distributions in $\R^N$ (see \cite[Remark 4.4]{Pe25}). They coincide with critical points of the $C^1$-functional
\[
E(u) = \frac{1}{2} \int_{\R^N} |\nabla u|^2\, dx + \frac{1}{2p}\, D_p(u) - \frac{\lambda}{p + 1} \int_{\R^N} |u|^{p+1}\, dx - \frac{1}{2^\ast} \int_{\R^N} |u|^{2^\ast} dx, \quad u \in W.
\]

The scaled eigenvalue problem associated with equation \eqref{sps-eq} is
\begin{equation} \label{sps-eigen}
- \Delta u + \left(\frac{1}{|x|^{N-2}} \star |u|^p\right) |u|^{p-2}\, u = \lambda\, |u|^{p-1}\, u \quad \text{in } \R^N.
\end{equation}
It has a sequence of positive eigenvalues $\lambda_k \nearrow \infty$ with radial eigenfunctions, given by the minimax scheme of Theorem \ref{thm:eigenvalues} (see \cite[Theorem 4.30]{Pe25} and \cite{MarMePe}). Let $S$ be the best constant for the Sobolev embedding $\D^{1,\,2}(\R^N) \incl L^{2^\ast}(\R^N)$. It was shown in \cite[Theorem 4.40]{Pe25} that if $N \ge 4$ and \eqref{sps-p} holds, then equation \eqref{sps-eq} has a nontrivial weak radial solution $u$ with $0 < E(u) < \frac{1}{N}\, S^{N/2}$ for all $\lambda > 0$ that are not in the sequence $\seq{\lambda_k}$. The main result of this section is the following theorem, which treats the resonant case and the intervals between consecutive eigenvalues.

\begin{theorem} \label{thm:sps}
Let $N \ge 4$, $1 < p < N/(N - 2)$, and $k \ge 1$. Assume that one of the following holds:
\begin{enumroman}
\item \label{thm:sps.i} $\lambda = \lambda_k$, and either $N \ge 5$, or $N = 4$ and $3/2 < p < 2$;
\item \label{thm:sps.ii} $\lambda_k < \lambda < \lambda_{k+1}$.
\end{enumroman}
Then equation \eqref{sps-eq} has a nontrivial weak radial solution $u$ with
\[
0 < E(u) < \frac{1}{N}\, S^{N/2}.
\]
\end{theorem}

Case \ref{thm:sps.i} answers the question raised in \cite[Remark 4.20]{Pe25} for equation \eqref{sps-eq} in the stated ranges of $N$ and $p$. The conclusion in case \ref{thm:sps.ii} is contained in \cite[Theorem 4.40]{Pe25}, but the proof given here is different and does not require truncating the set that replaces the eigenfunctions. Combining Theorem \ref{thm:sps} with \cite[Theorem 4.40]{Pe25} for $\lambda \in (0,\lambda_1)$ gives the following corollary.

\begin{corollary} \label{cor:sps}
Assume that either $N \ge 5$ and $1 < p < N/(N - 2)$, or $N = 4$ and $3/2 < p < 2$. Then equation \eqref{sps-eq} has a nontrivial weak radial solution $u$ with $0 < E(u) < \frac{1}{N}\, S^{N/2}$ for all $\lambda > 0$.
\end{corollary}

Set
\begin{equation} \label{sps-delta}
\delta = N - \frac{(p + 1)(N - 2)}{2} = \frac{N + 2 - (N - 2)\, p}{2}.
\end{equation}
By \eqref{sps-p}, $1 < \delta < 2$. The additional restriction in case \ref{thm:sps.i} of Theorem \ref{thm:sps} enters the proof only through the inequality
\begin{equation} \label{sps-H}
\delta < \frac{N^2 - 4}{2N},
\end{equation}
which holds for all $p$ satisfying \eqref{sps-p} if $N \ge 5$ since the right-hand side is then greater than $2$, and is equivalent to $p > 3/2$ if $N = 4$.

\begin{remark} \label{rem:sps-classical}
Condition \eqref{sps-H} is the counterpart for equation \eqref{sps-eq} of the dimensional restriction in the classical resonant problem. For the Br\'{e}zis-Nirenberg problem the perturbation is linear, which formally corresponds to $p = 1$ and $\delta = 2$ in \eqref{sps-delta}, and \eqref{sps-H} then reads $N^2 - 4N - 4 > 0$, i.e., $N \ge 5$. This is the range in which Capozzi et al.\! \cite{MR831041} obtained a nontrivial solution at an eigenvalue. Here $\delta < 2$, which leaves room for part of the range \eqref{sps-p} when $N = 4$. We do not know whether equation \eqref{sps-eq} with $\lambda = \lambda_k$ has a nontrivial solution when $N = 4$ and $1 < p \le 3/2$. The case $N = 3$ is not covered by the approach of \cite{Pe25} even off resonance (see \cite[Remark 4.41]{Pe25}).
\end{remark}

\begin{remark} \label{rem:sps-numerics}
Numerical computations indicate that the condition $p > 3/2$ in Theorem \ref{thm:sps} \ref{thm:sps.i} may be essential when $N = 4$ and $k = 1$. We computed radial solutions of equation \eqref{sps-eq} supported in balls, with at most two sign changes, for $p = 5/4,\, 3/2,\, 33/20$, and $7/4$, by a shooting method, and checked selected solutions against the Nehari and Pohozaev identities. Let $\mu_0$ and $\mu_1$ be the values of $\lambda$ for which we found a solution of equation \eqref{sps-eigen} that is positive in a ball, respectively one that changes sign once. We expect that $\mu_0 = \lambda_1$, but we have not proved this. We followed the branch of solutions of equation \eqref{sps-eq} with one sign change that starts at $\lambda = \mu_1$ and found the following.
\begin{enumroman}
\item For $p = 33/20$ and $7/4$, the branch crosses the value $\lambda = \mu_0$. This gives a solution at $\lambda = \mu_0$ with energy less than $S^2/4$, in agreement with Theorem \ref{thm:sps}.
\item For $p = 5/4$ and $3/2$, the values of $\lambda$ on the branch decrease and remain greater than $\mu_0$ in the computed range, while the solutions concentrate at the origin, their energies approach $S^2/4$, and $\lambda$ appears to tend to $\mu_0$.
\end{enumroman}
For $p = 5/4$ and $3/2$, the branches of positive solutions and of solutions with two sign changes that we computed did not give a solution at $\lambda = \mu_0$ either. This suggests that equation \eqref{sps-eq} with $\lambda = \lambda_1$ may have no nontrivial radial solution when $N = 4$ and $1 < p \le 3/2$. A similar phenomenon occurs for the Br\'{e}zis-Nirenberg problem in the unit ball of $\R^4$, where the second branch of radial solutions does not cross the first eigenvalue and there is no nontrivial radial solution when $\lambda$ is equal to this eigenvalue (see Arioli et al.\! \cite{MR2408345}). We emphasize that these computations are not a proof. They cover only finitely many values of $p$, a bounded part of each branch, and solutions of the form described above. The borderline case $p = 3/2$ is the most delicate.
\end{remark}

The rest of this section is devoted to the proof of Theorem \ref{thm:sps}.

\subsection{Abstract hypotheses}

Set
\[
\alpha = \frac{2}{p - 1}, \qquad \sigma = 2 \alpha + 2 - N = \frac{2 \delta}{p - 1} > 0,
\]
and consider the scaling
\[
u_t(x) = t^\alpha\, u(tx), \quad x \in \R^N,\, t \ge 0
\]
in $W$. A change of variables gives
\begin{equation} \label{sps-scalings}
\int_{\R^N} |\nabla u_t|^2\, dx = t^\sigma \int_{\R^N} |\nabla u|^2\, dx, \qquad D_p(u_t) = t^\sigma D_p(u), \qquad \int_{\R^N} |u_t|^{p+1}\, dx = t^\sigma \int_{\R^N} |u|^{p+1}\, dx
\end{equation}
since $2 \alpha p - N - 2 = \alpha\, (p + 1) - N = \sigma$. So
\begin{equation} \label{sps-norm-scaling}
\norm{u_t}^{4p} = t^{2p \sigma} \norm[L^2(\R^N)]{\nabla u}^{4p} + t^{2 \sigma} D_p(u)^2 \le \max \set{t^{2p \sigma},t^{2 \sigma}} \norm{u}^{4p} \quad \forall u \in W,\, t \ge 0.
\end{equation}
The mapping $(u,t) \mapsto u_t$ is a scaling in the sense of $(A_1)$--$(A_5)$ (see \cite[Proposition 4.1]{Pe25}). It is clearly linear, so $(A_{12})$ holds, and $(A_{13})$ holds with $\vartheta = \sigma/2p$ by \eqref{sps-norm-scaling}. The operators
\[
\As(u) v = \int_{\R^N} \nabla u \cdot \nabla v\, dx + \int_{\R^N} \left(\frac{1}{|x|^{N-2}} \star |u|^p\right) |u|^{p-2}\, uv\, dx, \qquad \Bs(u) v = \int_{\R^N} |u|^{p-1}\, uv\, dx
\]
are scaled operators on $W$ with the potentials
\[
I_\sigma(u) = \frac{1}{2} \int_{\R^N} |\nabla u|^2\, dx + \frac{1}{2p}\, D_p(u), \qquad J_\sigma(u) = \frac{1}{p + 1} \int_{\R^N} |u|^{p+1}\, dx
\]
and satisfy $(A_6)$--$(A_{11})$ (see \cite[Subsections 4.2, 4.5, and 4.11]{Pe25}).

The functional $u \mapsto \norm[L^2(\R^N)]{\nabla u}^2$ is strictly convex on $W$ since $\nabla u = \nabla v$ implies $u = v$ for $u, v \in W \subset L^{2^\ast}(\R^N)$, and $D_p$ is convex since $D_p^{1/2p}$ is a norm and $2p > 1$. So $I_\sigma$ is strictly convex. If $\norm{u} \ge 1$, then
\[
\max \bgset{\norm[L^2(\R^N)]{\nabla u},D_p(u)^{1/2p}} \ge 2^{- 1/4p} \norm{u} =: \varrho
\]
and hence
\[
I_\sigma(u) \ge \frac{1}{2p}\, \min \set{\varrho^2,\varrho^{2p}} \ge c \norm{u}^2
\]
for some constant $c > 0$, so \eqref{(S)} holds. Clearly, $J_\sigma$ is convex. So the hypotheses of Theorem \ref{thm:descent} are satisfied.

Let
\[
K(u) = \frac{1}{2^\ast} \int_{\R^N} |u|^{2^\ast} dx, \quad u \in W.
\]
Since $W \incl L^{2^\ast}(\R^N)$, $K \in C^1(W,\R)$ and $(K_1)$ and $(K_3)$ hold. Assumption $(K_2)$ holds with
\[
\gamma = \alpha\halfthin 2^\ast - N = \frac{2^\ast}{2}\, \sigma > \sigma.
\]
Let $\lambda \ge \lambda_1$. With $F = I_\sigma - \lambda\halfthin J_\sigma$, $E = F - K$ is the variational functional associated with equation \eqref{sps-eq}, and $(K_4)$ holds with
\[
c^\ast = \frac{1}{N}\, S^{N/2}
\]
by \cite[Proposition 4.9]{Pe25}, applied with the exponent $p + 1$ in the lower order term.
Since $\gamma/\sigma = 2^\ast/2$, the remark following Lemma \ref{lem:fiber} gives
\begin{equation} \label{sps-Q}
\max_{t \ge 0}\, E(w_t) = \frac{1}{N}\, \widetilde{Q}(w)^{N/2}, \quad \widetilde{Q}(w) := \frac{2 F(w)_+}{\norm[L^{2^\ast}(\R^N)]{w}^2}, \quad w \in W \setminus \set{0},
\end{equation}
so for a subset $M$ of $W \setminus \set{0}$,
\begin{equation} \label{sps-Q-S}
\sup_{w \in M}\, Q(w) < Q^\ast \iff \sup_{w \in M}\, \widetilde{Q}(w) < S.
\end{equation}

\subsection{Regularity of the sets \texorpdfstring{$T^l(\widetilde{\Psi}^\lambda)$}{}}

By \eqref{sps-delta},
\begin{equation} \label{sps-p-delta}
(N - 2)(p - 1) = 4 - 2 \delta.
\end{equation}
Since $p > 1$ and $\delta > 0$, there is a smallest integer $l_0 \ge 1$ such that
\begin{equation} \label{sps-l0}
p^{\,l_0}\, \delta > 2.
\end{equation}

\begin{lemma} \label{lem:sps-regularity}
Let $\lambda \ge \lambda_1$ and let $l_0$ be as in \eqref{sps-l0}. Then there exists $r > N/2$ and, for every $R > 0$, a constant $C_R > 0$ such that for every $l \ge l_0$ and every $u \in T^l(\widetilde{\Psi}^\lambda)$, there exists a radial function $g_u \in L^{(p+1)/p}(\R^N)$ such that
\begin{equation} \label{sps-g-eqn}
\int_{\R^N} \nabla u \cdot \nabla w\, dx + \int_{\R^N} \left(\frac{1}{|x|^{N-2}} \star |u|^p\right) |u|^{p-2}\, uw\, dx = \int_{\R^N} g_u\halfthin w\, dx \quad \forall w \in W
\end{equation}
and
\begin{equation} \label{sps-reg-bounds}
\norm[L^\infty(B_R)]{u} \le C_R, \qquad \norm[L^r(B_R)]{g_u} \le C_R.
\end{equation}
\end{lemma}

\begin{proof}
By Lemma \ref{lem:representation}, for every $l \ge 1$ and $u \in T^l(\widetilde{\Psi}^\lambda)$, \eqref{sps-g-eqn} holds with
\begin{equation} \label{sps-g}
g_u = \mu\, |\widetilde{u}_s|^{p-1}\, \widetilde{u}_s
\end{equation}
for some $\widetilde{u} \in T^{l-1}(\widetilde{\Psi}^\lambda)$, $\mu \in [\lambda_1,\lambda]$, and $s \in [s_1,s_2]$, and $g_u \in L^{(p+1)/p}(\R^N)$ since $W \incl L^{p+1}(\R^N)$. For $R > 0$ and $1 \le t < \infty$,
\begin{equation} \label{sps-g-scaling}
\norm[L^t(B_{2R})]{g_u} = \mu\halfthin s^{\alpha p - N/t} \norm[L^{tp}(B_{2Rs})]{\widetilde{u}}^p \le C \norm[L^{tp}(B_{2Rs_2})]{\widetilde{u}}^p,
\end{equation}
where $C$ depends only on $\lambda$, $s_1$, $s_2$, and $t$.

First we prove a local estimate. Let $u \in W$ satisfy \eqref{sps-g-eqn} for some radial function $g_u \in L^{(p+1)/p}(\R^N)$ and let $R > 0$. We claim that there exists a constant $C > 0$, depending only on $N$, $R$, and $t$, such that
\begin{equation} \label{sps-local}
\norm[L^m(B_R)]{u} \le C \left(\norm[L^t(B_{2R})]{g_u} + \norm[L^1(B_{2R})]{u}\right),
\end{equation}
where
\[
\frac{1}{m} = \frac{1}{t} - \frac{2}{N} \hquad \text{if } 1 < t < \frac{N}{2}, \qquad m = \infty \hquad \text{if } t > \frac{N}{2}.
\]
Set $\Phi_u = |x|^{-(N-2)} \star |u|^p$. For $R' > 0$, \eqref{sps-CS} gives
\[
\int_{B_{R'}} \Phi_u\, |u|^{p-1}\, dx = D(|u|^p,|u|^{p-1}\, \mathbf{1}_{B_{R'}}) \le C\, D_p(u)^{1/2} \norm[L^{2N/(N+2)}(B_{R'})]{|u|^{p-1}} < \infty
\]
since $u \in L^{2^\ast}(\R^N)$ and $2N\, (p - 1)/(N + 2) < 2^\ast$ by \eqref{sps-p}. So $\Phi_u\, |u|^{p-1} \in L^1_\loc(\R^N)$. For $w \in C^\infty_c(\R^N)$, the spherical average $\overline{w}$ of $w$ belongs to $C^\infty_{c,\rad}(\R^N) \subset W$, and each term in \eqref{sps-g-eqn} is unchanged when $\overline{w}$ is replaced with $w$ since $u$, $\Phi_u$, and $g_u$ are radial. So
\[
- \Delta u + \Phi_u\, |u|^{p-2}\, u = g_u
\]
in the sense of distributions in $\R^N$. Since $\Phi_u \ge 0$, Kato's inequality then gives
\[
- \Delta\, |u| \le \sign(u)\, \big(g_u - \Phi_u\, |u|^{p-2}\, u\big) \le |g_u|
\]
in the sense of distributions. Let $z$ be the Newtonian potential of $|g_u|\, \mathbf{1}_{B_{2R}}$. Then $z \ge 0$ and $|u| - z$ is subharmonic in $B_{2R}$, so the mean value inequality gives
\[
|u(x)| \le z(x) + \frac{1}{|B_R|} \int_{B_R(x)} |u|\, dy \le z(x) + \frac{1}{|B_R|} \int_{B_{2R}} |u|\, dy \quad \text{for a.a.\! } x \in B_R.
\]
The claim now follows from the Hardy-Littlewood-Sobolev inequality if $1 < t < N/2$ and from the H\"{o}lder inequality if $t > N/2$.

Set
\[
x_j = \frac{2 - p^{\,j}\, \delta}{N\halfthin (p - 1)}, \quad j \ge 0.
\]
Then $x_0 = 1/2^\ast$ by \eqref{sps-p-delta},
\begin{equation} \label{sps-recursion}
x_{j+1} = p\, x_j - \frac{2}{N} \quad \forall j \ge 0,
\end{equation}
$\seq{x_j}$ is decreasing, $x_j \ge 0$ for $j \le l_0 - 1$, and $x_{l_0} < 0$ by the definition of $l_0$. We will show by induction on $j$ that for $0 \le j \le l_0 - 1$ and every $R > 0$,
\begin{equation} \label{sps-induction}
T^j(\widetilde{\Psi}^\lambda) \text{ is bounded in } L^m(B_R) \text{ for all } m \in [1,\infty) \text{ with } \frac{1}{m} \ge x_j.
\end{equation}
For $j = 0$, this holds since $T^0(\widetilde{\Psi}^\lambda) = \widetilde{\Psi}^\lambda$ is a subset of the bounded set $\M$ and is therefore bounded in $L^{2^\ast}(\R^N)$. In particular, the last term in \eqref{sps-local} is bounded for $u \in \widetilde{\Psi}^\lambda$. Suppose \eqref{sps-induction} holds for some $j \le l_0 - 2$ and let $u \in T^{j+1}(\widetilde{\Psi}^\lambda)$. Then $\widetilde{u} \in T^j(\widetilde{\Psi}^\lambda)$ in \eqref{sps-g}. Since $x_j > 0$, taking $t = 1/(p\, x_j)$ in \eqref{sps-g-scaling} shows that $g_u$ is bounded in $L^t(B_{2R})$ for every $R > 0$, where
\[
\frac{2}{N} \le \frac{1}{t} = x_{j+1} + \frac{2}{N} \le \frac{p}{2^\ast} < 1
\]
by \eqref{sps-recursion}. If $x_{j+1} > 0$, then $1 < t < N/2$ and \eqref{sps-local} shows that $T^{j+1}(\widetilde{\Psi}^\lambda)$ is bounded in $L^m(B_R)$ for $1/m = x_{j+1}$. If $x_{j+1} = 0$, then $t = N/2$ and $g_u$ is bounded in $L^{t'}(B_{2R})$ for all $t' \in (1,N/2)$, so \eqref{sps-local} shows that $T^{j+1}(\widetilde{\Psi}^\lambda)$ is bounded in $L^m(B_R)$ for all $m < \infty$. So \eqref{sps-induction} holds for $j + 1$.

Now let $u \in T^{l_0}(\widetilde{\Psi}^\lambda)$. Then $\widetilde{u} \in T^{l_0-1}(\widetilde{\Psi}^\lambda)$ in \eqref{sps-g}. If $x_{l_0 - 1} > 0$, taking $t = r := 1/(p\, x_{l_0 - 1})$ in \eqref{sps-g-scaling} and using \eqref{sps-induction} shows that $g_u$ is bounded in $L^r(B_{2R})$ for every $R > 0$, where
\[
\frac{1}{r} = x_{l_0} + \frac{2}{N} < \frac{2}{N}
\]
by \eqref{sps-recursion}. If $x_{l_0 - 1} = 0$, then \eqref{sps-g-scaling} and \eqref{sps-induction} show that $g_u$ is bounded in $L^r(B_{2R})$ for every $r < \infty$ and $R > 0$. In both cases \eqref{sps-local} gives \eqref{sps-reg-bounds} for $l = l_0$ with some $r > N/2$. Since $T^l(\widetilde{\Psi}^\lambda) \subset T^{l_0}(\widetilde{\Psi}^\lambda)$ for $l \ge l_0$ by Lemma \ref{lem:descent}, the proof is complete.
\end{proof}

\begin{remark}
In the proof of Lemma \ref{lem:sps-regularity}, each application of the map $T$ improves the local integrability of the elements of $T^l(\widetilde{\Psi}^\lambda)$ by one step of the bootstrap for the linear equation $- \Delta u = g$, the defocusing nonlocal term being discarded by Kato's inequality. The number $l_0$ of steps depends only on $N$ and $p$. For example, $l_0 = 1$ if and only if $p\, \delta > 2$.
\end{remark}

\subsection{Uniform bounds near the origin}

Set $\Phi_u = |x|^{-(N-2)} \star |u|^p$.

\begin{lemma} \label{lem:sps-bounds}
Let $\lambda \ge \lambda_1$ and let $l_0$ be as in \eqref{sps-l0}. Then there exist a constant $C_0 > 0$ and, for every $R > 0$, a constant $C_R > 0$ such that for all $u \in T^{l_0+1}(\widetilde{\Psi}^\lambda)$,
\begin{equation} \label{sps-uni}
\norm[L^\infty(B_R)]{u} \le C_R, \qquad \norm[L^\infty(B_R)]{\Delta u} \le C_R, \qquad \norm[L^\infty(\R^N)]{\Phi_u} \le C_0.
\end{equation}
\end{lemma}

\begin{proof}
The first bound follows from Lemma \ref{lem:sps-regularity}. For the third, since $|u|^p$ is radial, Newton's theorem gives $\Phi_u(x) \le \Phi_u(0)$. The contribution of $B_1$ to $\Phi_u(0)$ is bounded by the first estimate. Let $A_j = \set{2^j \le |y| < 2^{j+1}}$, $j \ge 0$, and $m_j = \int_{A_j} |u|^p\, dy$. Then
\[
D_p(u) \ge \int_{A_j} \int_{A_j} \frac{|u(x)|^p\, |u(y)|^p}{|x - y|^{N-2}}\, dx\, dy \ge 2^{- (j+2)(N-2)}\, m_j^2,
\]
and $D_p$ is bounded on $\M$, so $m_j \le C\halfthin 2^{j\halfthin (N-2)/2}$ and hence
\[
\sum_{j \ge 0} \int_{A_j} \frac{|u(y)|^p}{|y|^{N-2}}\, dy \le \sum_{j \ge 0} 2^{- j\halfthin (N-2)}\, m_j \le C \sum_{j \ge 0} 2^{- j\halfthin (N-2)/2} < \infty.
\]

For the second bound, recall from the proof of Lemma \ref{lem:sps-regularity} that $- \Delta u = g_u - \Phi_u\, |u|^{p-2}\, u$ in the sense of distributions, where $g_u$ is given by \eqref{sps-g} with $\widetilde{u} \in T^{l_0}(\widetilde{\Psi}^\lambda)$. By Lemma \ref{lem:sps-regularity}, $\widetilde{u}$ is uniformly bounded on $B_{R s_2}$, so $g_u$ is uniformly bounded on $B_R$. Since $\Phi_u$ and $u$ are also bounded there, the claim follows.
\end{proof}

\subsection{Proof of Theorem \ref{thm:sps}}

Let $\varphi \in C^\infty_{c,\halfthin \rad}(\R^N)$ with $0 \le \varphi \le 1$, $\varphi \equiv 1$ on $B_{1/2}$, and $\supp \varphi \subset B_1$. For $0 < \eps \le \rho \le 1$, set
\[
\varphi_{\eps,\rho}(x) = \varphi\!\left(\frac{x}{\rho}\right) \frac{\big[N\halfthin (N - 2)\, \eps^2\big]^{(N-2)/4}}{\big(\eps^2 + |x|^2\big)^{(N-2)/2}}.
\]
Then $\varphi_{\eps,\rho} \in C^\infty_{c,\halfthin \rad}(\R^N)$ is supported in $B_\rho$ and
\begin{equation} \label{sps-bubble-1}
\int_{\R^N} |\nabla \varphi_{\eps,\rho}|^2\, dx = S^{N/2} + \O((\eps/\rho)^{N-2}), \qquad \int_{\R^N} \varphi_{\eps,\rho}^{2^\ast}\, dx = S^{N/2} + \O((\eps/\rho)^N)
\end{equation}
uniformly in $0 < \eps \le \rho \le 1$ (see \cite{MR709644}).

\begin{lemma} \label{lem:sps-bubble}
There exists a constant $C > 0$ such that
\begin{equation} \label{sps-bubble-2}
\int_{\R^N} \varphi_{\eps,\rho}^{p+1}\, dx \ge \frac{1}{C}\, \eps^\delta, \qquad D_p(\varphi_{\eps,\rho}) \le C \eps^\nu\halfthin (\abs{\log \eps} + 1)^2, \hquad \nu = \min \set{(N - 2)\, p,2 \delta}
\end{equation}
for all $0 < \eps \le \rho \le 1$.
\end{lemma}

\begin{proof}
For $s > 0$, the change of variable $x = \eps y$ gives
\[
\int_{B_R} \frac{\eps^{s\, (N-2)/2}}{\big(\eps^2 + |x|^2\big)^{s\, (N-2)/2}}\, dx = \eps^{N - s\, (N-2)/2} \int_{B_{R/\eps}} \frac{dy}{\big(1 + |y|^2\big)^{s\, (N-2)/2}} \quad \forall R > 0.
\]
Since $\varphi_{\eps,\rho}$ is a constant multiple of the integrand on $B_{\rho/2}$ and $\rho/2 \eps \ge 1/2$, taking $s = p + 1$ and $R = \rho/2$ gives the first inequality in \eqref{sps-bubble-2} by \eqref{sps-delta}. Since $\varphi_{\eps,\rho}$ is bounded by a constant multiple of the integrand and is supported in $B_1$, taking $R = 1$ gives
\[
\int_{\R^N} \varphi_{\eps,\rho}^s\, dx \le C \eps^{N - s\, (N-2)/2} \int_{B_{1/\eps}} \frac{dy}{\big(1 + |y|^2\big)^{s\, (N-2)/2}} \le C \begin{cases}
\eps^{s\, (N-2)/2} & \text{if } s < \frac{N}{N - 2}\\[5pt]
\eps^{N/2}\, (\abs{\log \eps} + 1) & \text{if } s = \frac{N}{N - 2}\\[5pt]
\eps^{N - s\, (N-2)/2} & \text{if } s > \frac{N}{N - 2}.
\end{cases}
\]
By \eqref{sps-CS},
\[
D_p(\varphi_{\eps,\rho}) \le C \left(\int_{\R^N} \varphi_{\eps,\rho}^s\, dx\right)^{(N+2)/N}, \quad s = \frac{2Np}{N + 2},
\]
and the second inequality in \eqref{sps-bubble-2} follows since
\[
\frac{s\, (N - 2)}{2}\, \frac{N + 2}{N} = p\, (N - 2), \qquad \left(N - \frac{s\, (N - 2)}{2}\right) \frac{N + 2}{N} = N + 2 - (N - 2)\, p = 2 \delta
\]
and $(N + 2)/N \le 2$.
\end{proof}

We are now ready to prove Theorem \ref{thm:sps}.

\begin{proof}[Proof of Theorem \ref{thm:sps}]
In case \ref{thm:sps.i}, since $\lambda_k \nearrow \infty$, replacing $k$ with the largest index $j$ for which $\lambda_j = \lambda_k$, we may assume that \eqref{gap} holds. So in both cases \eqref{gap} holds and $\lambda \in [\lambda_k,\lambda_{k+1})$. Set $v_\eps = \varphi_{\eps,1}$ for $0 < \eps \le 1$. By \eqref{sps-bubble-1} and \eqref{sps-bubble-2}, $V = \set{v_\eps : 0 < \eps \le 1}$ is a bounded subset of $W \setminus \set{0}$.

Let $s_0 > 0$ be as in Corollary \ref{cor:criterion} for this $V$, and let $A_0 = K_{\lambda_k,\halfthin l_0+1}$, i.e., take $l = l_0 + 1$. Then $A_0 \subset \widetilde{\Psi}^{\lambda_k}$. By Lemma \ref{lem:sps-bounds}, the elements of $A_0$ are uniformly bounded in $B_R$ for every $R > 0$. On the other hand, $\pi(v_\eps) = (v_\eps)_\tau$ with $\tau = I_\sigma(v_\eps)^{-1/\sigma}$ bounded away from zero, so $(v_\eps)_\tau(0) \to \infty$ as $\eps \to 0$. So $\pi(v_\eps) \notin A_0$ for all sufficiently small $\eps$, and \ref{cor:criterion.i} holds.

It remains to verify \ref{cor:criterion.ii}. In view of \eqref{sps-Q-S}, it is enough to find $c > 0$ such that for all sufficiently small $\eps$, all $u \in T^{l_0+1}(\widetilde{\Psi}^{\lambda_k})$, and all $s \in [0,s_0]$,
\begin{equation} \label{sps-goal}
2 F(w) - S \norm[L^{2^\ast}(\R^N)]{w}^2 \le - c\, \eps^\delta, \qquad w = a + b, \quad a = u_s, \quad b = v_\eps.
\end{equation}
Indeed, $\norm[L^{2^\ast}(\R^N)]{w}$ is bounded, and the resulting bound $\widetilde{Q}(w) \le S - c' \eps^\delta$ then extends to $u \in A_0$ by continuity. In what follows $C$ and $c$ denote generic positive constants independent of $u$, $s$, and $\eps$.

Since $a(x) = s^\alpha\, u(sx)$, $\Delta a(x) = s^{\alpha + 2}\, (\Delta u)(sx)$, $\Phi_a(x) = s^\alpha\, \Phi_u(sx)$, and $\alpha + 2 = \alpha p$, Lemma \ref{lem:sps-bounds} with $R = s_0$ gives
\begin{equation} \label{sps-a}
|a| \le C s^\alpha, \quad |\Delta a| \le C s^{\alpha p} \quad \text{in } B_1, \qquad \Phi_a \le C s^\alpha \quad \text{in } \R^N.
\end{equation}
Moreover, $b$ is supported in $B_1$ and, by the proof of Lemma \ref{lem:sps-bubble},
\begin{equation} \label{sps-b}
\begin{gathered}
\int_{\R^N} \big(b + b^{2^\ast - 1}\big)\, dx \le C \eps^{(N-2)/2}, \qquad \int_{\R^N} b^p\, dx \le C \eps^{p\halfthin (N-2)/2},\\[5pt]
\norm[L^{2N/(N+2)}(\R^N)]{b}^2 \le C \eps^{\min \set{N-2,4}}\, (\abs{\log \eps} + 1)^2.
\end{gathered}
\end{equation}

\emph{Gradient and power terms.} By \eqref{sps-a} and \eqref{sps-b},
\begin{equation} \label{sps-grad}
\abs{\int_{\R^N} \nabla a \cdot \nabla b\, dx} = \abs{\int_{B_1} (\Delta a)\, b\, dx} \le C s^{\alpha p}\, \eps^{(N-2)/2},
\end{equation}
and, for $m = p + 1$ and $m = 2^\ast$,
\begin{multline} \label{sps-power}
\abs{\int_{\R^N} \big(|w|^m - |a|^m - b^m\big)\, dx} \le C \int_{B_1} \big(|a|^{m-1}\, b + |a|\, b^{m-1}\big)\, dx\\[5pt]
\le C \big(s^{\alpha\halfthin (m-1)} + s^\alpha\big)\, \eps^{(N-2)/2}.
\end{multline}
Here we used $\int b^p \le C \eps^{p\halfthin (N-2)/2} \le C \eps^{(N-2)/2}$ when $m = p + 1$.

\emph{Nonlocal term.} Since $1 < p < 2$,
\[
|a + b|^p \le |a|^p + b^p + h, \qquad 0 \le h \le C |a|^{p-1}\, b.
\]
Hence
\[
D_p(w) \le D_p(a) + D_p(b) + 2 D(|a|^p,b^p) + 2 D(|a|^p,h) + 2 D(b^p,h) + D(h,h).
\]
Since $\alpha\halfthin (p - 1) = 2$, \eqref{sps-a} and \eqref{sps-b} give
\begin{gather*}
D(|a|^p,b^p) = \int \Phi_a\, b^p\, dx \le C s^\alpha\, \eps^{p\halfthin (N-2)/2}, \qquad D(|a|^p,h) = \int \Phi_a\, h\, dx \le C s^{\alpha p}\, \eps^{(N-2)/2},\\[5pt]
D(h,h) \le C \norm[L^{2N/(N+2)}(\R^N)]{h}^2 \le C s^4\, \eps^{\min \set{N-2,4}}\, (\abs{\log \eps} + 1)^2,
\end{gather*}
and $D(b^p,h) \le D_p(b)^{1/2}\, D(h,h)^{1/2}$. Since $\nu > \delta$ and $\min \set{N - 2,4} \ge 2 > \delta$, \eqref{sps-bubble-2} and the estimate for $D(h,h)$ show that $D_p(b)$, $D(h,h)$, and $D(b^p,h)$ are $\o(\eps^\delta)$ uniformly in $s \in [0,s_0]$. As $s \le s_0$, it follows that
\begin{equation} \label{sps-D}
D_p(w) \le D_p(a) + C s^\alpha\, \eps^{(N-2)/2} + \o(\eps^\delta).
\end{equation}

\emph{Critical term.} Set $X = \int |a|^{2^\ast} dx$ and $Y_\eps = \int b^{2^\ast} dx$. Since $T^{l_0+1}(\widetilde{\Psi}^{\lambda_k}) \subset K_{\lambda_k,\halfthin 1}$ by Lemma \ref{lem:descent} and $K$ is positive on the compact set $K_{\lambda_k,\halfthin 1} \subset \M$, $K$ is bounded away from zero on $T^{l_0+1}(\widetilde{\Psi}^{\lambda_k})$. So $X = s^\gamma \int |u|^{2^\ast} dx \ge c\, s^\gamma$ and $X + Y_\eps \le C$. By \eqref{sps-power}, $\int |w|^{2^\ast} \ge X + Y_\eps - C s^\alpha\, \eps^{(N-2)/2}$. Since $Y_\eps$ is bounded away from zero and $\tau \mapsto \tau^{2/2^\ast}$ is concave, this gives
\begin{equation} \label{sps-K-w}
\norm[L^{2^\ast}(\R^N)]{w}^2 \ge Y_\eps^{\,2/2^\ast} + c\, s^\gamma - C s^\alpha\, \eps^{(N-2)/2}.
\end{equation}

\emph{Conclusion.} Since $u \in \widetilde{\Psi}^{\lambda_k}$,
\[
F(a) = s^\sigma F(u) \le - \eta\halfthin s^\sigma, \qquad \eta = \frac{\lambda}{\lambda_k} - 1 \ge 0,
\]
and \eqref{sps-bubble-1} and \eqref{sps-bubble-2} give
\[
\int |\nabla b|^2\, dx - S\, Y_\eps^{\,2/2^\ast} - \frac{2 \lambda}{p + 1} \int b^{p+1}\, dx \le C \eps^{N-2} - c\, \eps^\delta.
\]
Combining these with \eqref{sps-grad}--\eqref{sps-K-w} gives
\begin{equation} \label{sps-main}
2 F(w) - S \norm[L^{2^\ast}(\R^N)]{w}^2 \le - c\, \eps^\delta + \o(\eps^\delta) + C s^\alpha\, \eps^{(N-2)/2} - c\, s^\gamma - 2 \eta\halfthin s^\sigma.
\end{equation}

In case \ref{thm:sps.i}, $\eta = 0$. Since $\delta > 1$,
\[
\gamma - \alpha = \frac{2\, (N \delta - N + 2)}{(N - 2)(p - 1)} > 0, \qquad \frac{\gamma}{\gamma - \alpha} = \frac{N \delta}{N \delta - N + 2},
\]
so Young's inequality gives
\[
C s^\alpha\, \eps^{(N-2)/2} - c\, s^\gamma \le C \eps^{\beta}, \qquad \beta = \frac{N\halfthin (N - 2)\, \delta}{2\, (N \delta - N + 2)}.
\]
Moreover, $\beta > \delta$ if and only if $N (N - 2) > 2\, (N \delta - N + 2)$, which is \eqref{sps-H}.

In case \ref{thm:sps.ii}, $\eta > 0$. Since $\sigma - \alpha = 2\, (\delta - 1)/(p - 1) > 0$, Young's inequality gives
\[
C s^\alpha\, \eps^{(N-2)/2} - 2 \eta\halfthin s^\sigma \le C \eps^{\beta'}, \qquad \beta' = \frac{(N - 2)\, \delta}{2\, (\delta - 1)},
\]
with $C$ now depending also on $\eta$, and $\beta' > \delta$ since $\delta < 2 \le N/2$. So no condition beyond \eqref{sps-p} is needed.

In both cases \eqref{sps-goal} follows from \eqref{sps-main}. So Corollary \ref{cor:criterion} gives a nontrivial critical point $u$ of $E$ with $0 < E(u) < \frac{1}{N}\, S^{N/2}$, which is a nontrivial weak radial solution of equation \eqref{sps-eq}.
\end{proof}

\def\cprime{$''$}

\end{document}